\documentclass[11pt,twoside]{article} 
\usepackage{bbm}
\usepackage{amsmath,amssymb,amsthm}
\usepackage{hyperref}
\hypersetup{
	colorlinks,
	citecolor=black,
	filecolor=black,
	linkcolor=black,
	urlcolor=black}

\makeatletter
\newcommand*{\mint}[1]{%
	\mint@l{#1}{}%
}
\newcommand*{\mint@l}[2]{%
	\@ifnextchar\limits{%
		\mint@l{#1}%
	}{%
		\@ifnextchar\nolimits{%
			\mint@l{#1}%
		}{%
			\@ifnextchar\displaylimits{%
				\mint@l{#1}%
			}{%
				\mint@s{#2}{#1}%
			}%
		}%
	}%
}
\newcommand*{\mint@s}[2]{%
	\@ifnextchar_{%
		\mint@sub{#1}{#2}%
	}{%
		\@ifnextchar^{%
			\mint@sup{#1}{#2}%
		}{%
			\mint@{#1}{#2}{}{}%
		}%
	}%
}
\def\mint@sub#1#2_#3{%
	\@ifnextchar^{%
		\mint@sub@sup{#1}{#2}{#3}%
	}{%
		\mint@{#1}{#2}{#3}{}%
	}%
}
\def\mint@sup#1#2^#3{%
	\@ifnextchar_{%
		\mint@sup@sub{#1}{#2}{#3}%
	}{%
		\mint@{#1}{#2}{}{#3}%
	}%
}
\def\mint@sub@sup#1#2#3^#4{%
	\mint@{#1}{#2}{#3}{#4}%
}
\def\mint@sup@sub#1#2#3_#4{%
	\mint@{#1}{#2}{#4}{#3}%
}
\newcommand*{\mint@}[4]{%
	\mathop{}%
	\mkern-\thinmuskip
	\mathchoice{%
		\mint@@{#1}{#2}{#3}{#4}%
		\displaystyle\textstyle\scriptstyle
	}{%
		\mint@@{#1}{#2}{#3}{#4}%
		\textstyle\scriptstyle\scriptstyle
	}{%
		\mint@@{#1}{#2}{#3}{#4}%
		\scriptstyle\scriptscriptstyle\scriptscriptstyle
	}{%
		\mint@@{#1}{#2}{#3}{#4}%
		\scriptscriptstyle\scriptscriptstyle\scriptscriptstyle
	}%
	\mkern-\thinmuskip
	\int#1%
	\ifx\\#3\\\else_{#3}\fi
	\ifx\\#4\\\else^{#4}\fi
}
\newcommand*{\mint@@}[7]{%
	\begingroup
	\sbox0{$#5\int\m@th$}%
	\sbox2{$#5\int_{}\m@th$}%
	\dimen2=\wd0 %
	\let\mint@limits=#1\relax
	\ifx\mint@limits\relax
	\sbox4{$#5\int_{\kern1sp}^{\kern1sp}\m@th$}%
	\ifdim\wd4>\wd2 %
	\let\mint@limits=\nolimits
	\else
	\let\mint@limits=\limits
	\fi
	\fi
	\ifx\mint@limits\displaylimits
	\ifx#5\displaystyle
	\let\mint@limits=\limits
	\fi
	\fi
	\ifx\mint@limits\limits
	\sbox0{$#7#3\m@th$}%
	\sbox2{$#7#4\m@th$}%
	\ifdim\wd0>\dimen2 %
	\dimen2=\wd0 %
	\fi
	\ifdim\wd2>\dimen2 %
	\dimen2=\wd2 %
	\fi
	\fi
	\rlap{%
		$#5%
		\vcenter{%
			\hbox to\dimen2{%
				\hss
				$#6{#2}\m@th$%
				\hss
			}%
		}%
		$%
	}%
	\endgroup
}
\usepackage{mathrsfs}
\usepackage{amssymb}
\usepackage{amsmath}
\usepackage{amsthm}
\usepackage{amsfonts}
\usepackage{soul}
\usepackage{color}

\definecolor{myhighlightcolor}{rgb}{1,1,0}
\usepackage{graphicx}
\usepackage[active]{srcltx}
\usepackage{tikz}
\usepackage{pgflibraryarrows}
\usepackage{pgflibrarysnakes}

\usepackage[cp1252]{inputenc}

\usepackage{mathrsfs}
\usepackage{graphicx}

\usepackage[active]{srcltx}

\allowdisplaybreaks

\usepackage{titletoc}
\titlecontents{section}[0pt]{\addvspace{2pt}\filright}
{\contentspush{\thecontentslabel\ }}
{}{\titlerule*[8pt]{.}\contentspage}

\def\loc{{\mathop\mathrm{\,loc\,}}}

\def\lip{{\mathop\mathrm{\,Lip}}}

\def\bint{{\ifinner\rlap{\bf\kern.35em--}
		\int\else\rlap{\bf\kern.45em--}\int\fi}\ignorespaces}

\def\bbint{{\ifinner\rlap{\bf\kern.35em--}
		\hspace{0.078cm}\int\else\rlap{\bf\kern.45em--}\int\fi}\ignorespaces}

\newcommand{\R}{\mathbb{R}}

\newtheorem{thm}{Theorem}[section]
\newtheorem{lem}[thm]{Lemma}
\newtheorem{rem}[thm]{Remark}
\newtheorem{defn}[thm]{Definition}
\numberwithin{equation}{section}

\newtheoremstyle{customproof}
{\topsep}
{\topsep}
{\itshape}
{0pt}
{\bfseries}
{.}
{0.5em}
{}

\theoremstyle{customproof}

\title
{\Large\bf
	Sobolev spaces on quasi-Riemannian manifolds
}
\author{ Xiangyu Tang and Yuan Zhou}
\date{}

\begin{document}
	\arraycolsep=1pt
	\allowdisplaybreaks
	\maketitle
	\begin{center}
		\begin{minipage}{13.5cm}\small
			\noindent{\bf Abstract.}\quad
			\setlength{\parindent}{2em}
			We characterize quasi-Riemannian manifolds in the sense of
			De Giorgi by a metric speed identity along $2$-test plans.
			On complete quasi-Riemannian manifolds, we prove that five
			notions of Sobolev spaces agree for $1<p<\infty$ and identify
			the corresponding pointwise norms and energies.
		\end{minipage}
	\end{center}
	
	\section{Introduction}
	\label{sec:introduction}
	
	Let $M$ be a connected $n$-dimensional Lipschitz manifold equipped
	with a measurable, locally uniformly elliptic Riemannian metric $g$.
	We denote the induced distance and volume measure by $d_g$ and
	$\mu_g$, respectively (see \cite[Appendix]{Radmacher}).
	
	\begin{thm}\label{thm:curve-speeds}
		The following statements are equivalent.
		\begin{enumerate}
			\item[\textup{(i)}]
			For every $f\in\operatorname{Lip}(M,d_g)$,
			$\operatorname{Lip}_{d_g}f=|\nabla_g f|_g$
			$\mu_g$-almost everywhere on $M$.
			
			\item[\textup{(ii)}]
			$\mathcal H^n_{d_g}=\mu_g$ as Borel measures on $M$.
			
			\item[\textup{(iii)}]
			For $\mu_g$-almost every $p\in M$ and every Lipschitz curve
			$\gamma:(-\varepsilon,\varepsilon)\to(M,d_g)$ with $\gamma(0)=p$
			that is differentiable at $0$, the metric derivative at $0$ exists and
			\begin{equation}\label{eq:manifold-curve-speed}
				|\dot\gamma|_{d_g}(0)=|\dot\gamma(0)|_{g(p)}.
			\end{equation}
			
			\item[\textup{(iv)}]
			For every $2$-test plan $\pi$ on $(M,d_g,\mu_g)$,
			$\pi$-almost every absolutely continuous curve
			$\gamma:[0,1]\to(M,d_g)$ satisfies
			\begin{equation}\label{eq:ryborz-curve-speed}
				|\dot\gamma|_{d_g}(t)=|\dot\gamma(t)|_{g(\gamma(t))}
				\qquad\text{for almost every }t\in(0,1).
			\end{equation}
		\end{enumerate}
	\end{thm}
	The metric derivative (or metric speed) of an absolutely continuous
	curve $\gamma:I\to(M,d_g)$ is given by
	\[
	|\dot\gamma|_{d_g}(t)
	:=\lim_{h\to0}\frac{d_g(\gamma(t+h),\gamma(t))}{|h|}
	\]
	whenever the limit exists. By \cite[Theorem~2.2(i)]{Ambrosio1990},
	this limit exists for almost every $t\in I$.
	
	The equivalence of \textup{(i)}, \textup{(ii)} and \textup{(iii)}
	was proved in \cite[Theorem~1.1]{Radmacher}.
	Ryborz~\cite[Question~2]{Ryborz2026} asked under which
	regularity assumptions on $g$ the speed identity
	\eqref{eq:ryborz-curve-speed} holds for every $2$-test plan.
	Here we establish the equivalence of \textup{(iii)} and
	\textup{(iv)}. In particular, the sufficient conditions
	in the last assertion of \cite[Theorem~1.1]{Radmacher}
	yield an affirmative answer to Ryborz's question.
	
	In the terminology of De Giorgi~\cite[Chapter~3]{DeGiorgi1990}, we call
	$(M,d_g,g)$ a \emph{quasi-Riemannian manifold} if both the
	Rademacher property \textup{(i)} and the volume identity
	\textup{(ii)} hold. As he observed in \S1.6 of the same chapter,
	these two properties allow one to define Sobolev spaces
	in terms of the distance $d_g$.
	Indeed, for every compactly supported Lipschitz function $f$
	on such a manifold and every $1<p<\infty$,
	\[
	\frac1p\int_M \bigl(\operatorname{Lip}_{d_g}f\bigr)^p
	\,d\mathcal H^n_{d_g}
	=
	\frac1p\int_M |\nabla_g f|_g^p\,d\mu_g.
	\]
	Fix $1<p<\infty$. Relaxing the metric energy on the left in
	$L^p(M,\mathcal H^n_{d_g})$ gives the $p$-Cheeger energy
	$\operatorname{Ch}_p$ (Definition~\ref{def:p-cheeger-energy}). We set
	\[
	W^{1,p}_{\mathrm{Ch}}(M,d_g,\mathcal H^n_{d_g})
	:=
	\bigl\{f\in L^p(M,\mathcal H^n_{d_g}):
	\operatorname{Ch}_p(f)<\infty\bigr\}.
	\]
	We denote the minimal $p$-relaxed slope of $f$, when it exists,
	by $|Df|_{*,p}$ (see Definition~\ref{def:p-relaxed-slope}).
	
	For $q=p/(p-1)$, see Definitions~\ref{def:test-plan}
	and~\ref{def:p-weak-upper-gradient} for $q$-test plans and
	$p$-weak upper gradients.
	The corresponding Sobolev space (see \cite[Definition~2.5]{GigliNobili2022}) is
	\[
	W^{1,p}_{\mathrm{UG}}(M,d_g,\mu_g)
	:=
	\bigl\{f\in L^p(M,\mu_g):
	f \text{ admits a } p\text{-weak upper gradient }G\in L^p(M,\mu_g)\bigr\}.
	\]
	By the discussion after \cite[Definition~2.4]{GigliNobili2022},
	every $f\in W^{1,p}_{\mathrm{UG}}(M,d_g,\mu_g)$ admits a minimal
	$p$-weak upper gradient, which we denote by $|Df|_{\mathrm{w},p}$.
	
	For $f\in L^1_{\mathrm{loc}}(M,\mu_g)$, let $df$ be its weak
	differential, when it exists, in the sense of
	\eqref{eq:chart-weak-differential} (see also
	\cite[\S3.2]{KangasniemiPrywes2025}). We define
	\[
	W^{1,p}_{\mathrm{diff}}(M,g,\mu_g)
	:=
	\bigl\{f\in L^p(M,\mu_g):
	f\text{ has a weak differential }df
	\text{ with }|df|_{g^{-1}}\in L^p(M,\mu_g)\bigr\}.
	\]
	
	Fix a countable Lipschitz atlas
	$\{(U_\alpha,\phi_\alpha)\}_{\alpha\in\Lambda}$ with
	$\phi_\alpha(U_\alpha)=\mathbb R^n$ for each $\alpha$.
	Write $f_\alpha:=f\circ\phi_\alpha^{-1}$ and denote by
	$\nabla_g f$ the weak Riemannian gradient of $f$
	as in \eqref{eq:weak-differential-coordinate-norm}.
	For $1\le p<\infty$, we define
	\[
	W^{1,p}_{\mathrm{co}}(M,g,\mu_g)
	:=
	\left\{
	f\in L^p(M,\mu_g)\;\middle|\;
	\begin{aligned}
		& f_\alpha\in W^{1,p}_{\mathrm{loc}}(\mathbb R^n)
		\quad\text{for every }\alpha\in\Lambda,\\
		& |\nabla_g f|_g\in L^p(M,\mu_g)
	\end{aligned}
	\right\}.
	\]
	
	Finally, with $\operatorname{ap.Lip}_{d_g}f$ denoting the approximate
	pointwise Lipschitz constant of $f$ (see Section~\ref{sec:geometric-preliminaries}), we define
	\[
	W^{1,p}_{\mathrm{ap}}(M,d_g,\mu_g)
	:=
	\left\{
	f\in L^p(M,\mu_g)\;\middle|\;
	\begin{aligned}
		& f_\alpha\in W^{1,1}_{\mathrm{loc}}(\mathbb R^n)
		\quad\text{for every }\alpha\in\Lambda,\\
		& \operatorname{ap.Lip}_{d_g}f\in L^p(M,\mu_g)
	\end{aligned}
	\right\}.
	\]
	
	Under the volume identity, all five spaces are subspaces of $L^p(M,\mu_g)$.
	We now compare the spaces and their associated energies.
	
	\begin{thm}\label{thm:sobolev-equivalence}
		Let $(M,d_g,g)$ be a complete quasi-Riemannian manifold.
		Then, for every $1<p<\infty$,
		\[
		\begin{aligned}
			W^{1,p}_{\mathrm{Ch}}(M,d_g,\mathcal H^n_{d_g})
			&=W^{1,p}_{\mathrm{UG}}(M,d_g,\mu_g)
			=W^{1,p}_{\mathrm{diff}}(M,g,\mu_g)\\
			&=W^{1,p}_{\mathrm{co}}(M,g,\mu_g)
			=W^{1,p}_{\mathrm{ap}}(M,d_g,\mu_g).
		\end{aligned}
		\]
		Moreover, for every $f$ in this common space,
		\begin{equation}\label{eq:five-pointwise-quantities}
			|Df|_{\mathrm{w},p}
			=|\nabla_g f|_g
			=\operatorname{ap.Lip}_{d_g}f
			\qquad\mu_g\text{-almost everywhere on }M.
		\end{equation}
		In particular,
		\[
		\operatorname{Ch}_p(f)
		=\frac1p\int_M |\nabla_g f|_g^p\,d\mu_g.
		\]
	\end{thm}
	
	Sobolev spaces on metric measure spaces can be defined by
	relaxing upper gradients~\cite{Cheeger1999}.
	In the Newtonian approach~\cite{Shanmugalingam2000}, the upper
	gradient inequality is required to hold outside a family of curves
	of $p$-modulus zero~\cite{KoskelaMacManus1998}.
	The equality $W^{1,p}_{\mathrm{Ch}}=W^{1,p}_{\mathrm{UG}}$ in
	Theorem~\ref{thm:sobolev-equivalence} relies on the identification
	of minimal $p$-relaxed slopes with minimal $p$-weak upper gradients
	defined via test plans \cite[Theorem~7.4 and \S8.2]{AGS2013}.
	In Lemma~\ref{lem:weak-upper-gradient-coordinate-characterization},
	we use the Rademacher property to characterize $p$-weak upper
	gradients in local coordinates and obtain
	$|Df|_{\mathrm{w},p}=|\nabla_g f|_g$ almost everywhere.
	
	\section{Preliminaries}
	\label{sec:geometric-preliminaries}
	
	We write $B(x,r)$ for the Euclidean ball and $B_d(x,r)$ for the
	ball in a metric space $(X,d)$. We normalize $\mathcal H^n_d$ so
	that it agrees with Lebesgue measure $\mathcal L^n$ when $d$ is
	the Euclidean distance on $\mathbb R^n$. For a locally Lipschitz function $u$ on $(X,d)$, we define its
	pointwise Lipschitz constant by
	\begin{equation}\label{pointlip}
		\lip_d u(x)
		:=\limsup_{\substack{y\to x\\y\ne x}}
		\frac{|u(y)-u(x)|}{d(x,y)}.
	\end{equation}
	
	\subsection{Lipschitz manifolds and weak differentials}
	\label{subsec:weak-differentials}
	
	We briefly recall the geometric framework from
	\cite[Appendix]{Radmacher}.
	
	Let $\{(U_\alpha,\phi_\alpha)\}_{\alpha\in\Lambda}$ be the countable
	Lipschitz atlas of $M$ fixed in Section~\ref{sec:introduction},
	where $\phi_\alpha(U_\alpha)=\mathbb R^n$ and the transition maps
	are locally bi-Lipschitz.
	For almost every $x\in\phi_\alpha(U_\alpha\cap U_\beta)$, write
	\[
	y=(\phi_\beta\circ\phi_\alpha^{-1})(x),
	\qquad
	J_{\alpha\beta}(x)=D(\phi_\beta\circ\phi_\alpha^{-1})(x).
	\]
	The coordinate matrices of the measurable Riemannian metric
	$g=\{g_\alpha\}_{\alpha\in\Lambda}$ satisfy
	\begin{equation}\label{gtrans}
		g_\alpha(x)
		=J_{\alpha\beta}(x)^{\mathsf T}
		g_\beta(y)J_{\alpha\beta}(x).
	\end{equation}
	We call $g$ \emph{locally uniformly elliptic} if, for every
	$\alpha\in\Lambda$ and every $R>0$, there exists
	$\lambda_{\alpha,R}\in(0,1)$ such that, for almost every
	$x\in B(0,R)$,
	\begin{equation}\label{ellip}
		\lambda_{\alpha,R}|\xi|^2
		\le g_\alpha(x)(\xi,\xi)
		\le \frac{1}{\lambda_{\alpha,R}}|\xi|^2
		\qquad\text{for all }\xi\in\mathbb R^n.
	\end{equation}
	For each $\alpha\in\Lambda$, we may assume that
	$\lambda_{\alpha,R}$ is nonincreasing in $R$ and that there is
	a null set $E_\alpha\subset\mathbb R^n$ such that
	\eqref{ellip} holds for every $R>0$ and every
	$x\in B(0,R)\setminus E_\alpha$.
	The Riemannian volume measure $\mu_g$ satisfies
	\begin{equation}\label{riem-vol}
		(\phi_\alpha)_\#(\mu_g|_{U_\alpha})
		=\mu_{g_\alpha}
		=\sqrt{\det g_\alpha}\,\mathcal L^n
		\qquad\text{for every }\alpha\in\Lambda.
	\end{equation}
	
	For $p\in M$, write $\Lambda(p)=\{\alpha\in\Lambda:p\in U_\alpha\}$.
	Let $M^\ast\subset M$ be the set of full $\mu_g$-measure
	constructed in \cite[Appendix]{Radmacher}.
	For every $p\in M^\ast$, $\alpha,\beta\in\Lambda(p)$ and
	$x=\phi_\alpha(p)$, $J_{\alpha\beta}(x)$ exists,
	\eqref{gtrans} holds at $x$, and \eqref{ellip} holds at $x$
	whenever $R>|x|$.
	Denoting by $T_pM$ the tangent space at $p$, we have
	\[
	v_\beta=J_{\alpha\beta}(x)v_\alpha,
	\qquad
	g(p)(v,w)=\langle g_\alpha(x)v_\alpha,w_\alpha\rangle
	\qquad\text{for every }v,w\in T_pM.
	\]
	
	Following \cite[Appendix]{Radmacher}, we set
	\[
	\lip_{\loc}(M)
	:=
	\bigl\{f:M\to\mathbb R :
	f_\alpha=f\circ\phi_\alpha^{-1}\in\lip_{\loc}(\mathbb R^n)
	\text{ for every }\alpha\in\Lambda\bigr\}.
	\]
	The Riemannian distance $d_g$ induced by $g$ is defined by
	\begin{equation}\label{eq:manifold-intrinsic-distance}
		d_g(p,q)
		:=\sup\left\{
		|u(p)-u(q)|:
		u\in\lip_{\loc}(M),\
		|\nabla_g u|_g\le1\quad\mu_g\text{-a.e. on }M
		\right\}.
	\end{equation}
	Similarly, for each $\alpha\in\Lambda$, we define the intrinsic
	distance associated with $g_\alpha$ by
	\begin{equation}\label{eq:coordinate-intrinsic-distance}
		d_{g_\alpha}(x,y)
		:=\sup\left\{
		|u(x)-u(y)|:
		u\in\lip_{\loc}(\mathbb R^n),\
		\bigl|g_\alpha^{-1/2}Du\bigr|\le1
		\quad\text{a.e. in }\mathbb R^n
		\right\}.
	\end{equation}
	For any $E\subset M$ and any function $u:E\to\mathbb R$, set
	\[
	\|u\|_{\lip(E,d_g)}
	:=
	\sup_{\substack{p,q\in E\\p\ne q}}
	\frac{|u(p)-u(q)|}{d_g(p,q)}.
	\]
	We denote by $\lip(M,d_g)$ the collection of all functions
	$u:M\to\mathbb R$ with $\|u\|_{\lip(M,d_g)}<\infty$ and set
	\[
	\lip_{\loc}(M,d_g)
	:=
	\bigl\{u\in C^0(M):
	\|u\|_{\lip(K,d_g)}<\infty
	\text{ for every compact set }K\subset M\bigr\}.
	\]
	By \cite[Lemma~6.2]{Radmacher}, we have
	$
	\lip_{\loc}(M)=\lip_{\loc}(M,d_g).
	$

	We now extend the differential and the Riemannian gradient
	defined in \cite[Appendix]{Radmacher} for locally Lipschitz
	functions to functions admitting weak derivatives in local
	coordinates.
	
	Denote by $T_p^\prime M$ the dual space of $T_pM$.
	A one-form $\omega$ assigns a covector $\omega(p)\in T_p^\prime M$
	to $\mu_g$-almost every $p\in M^\ast$.
	For $\alpha\in\Lambda(p)$ and $x=\phi_\alpha(p)$, let
	$\omega_\alpha(x)=(\omega_{\alpha,i}(x))_{i=1}^n$ be its
	coordinate vector, characterized by
	\[
	\omega(p)(v)=\langle\omega_\alpha(x),v_\alpha\rangle
	\qquad\text{for every }v\in T_pM.
	\]
	We call $\omega$ measurable if the components of $\omega_\alpha$
	are measurable for every $\alpha\in\Lambda$.
	
	We define the pointwise norm of $\omega$ by the dual norm
	\[
	|\omega|_{g^{-1}}(p)
	:=\sup_{\substack{v\in T_pM\\g(p)(v,v)\le1}}
	|\omega(p)(v)|
	=\sup_{|\xi|\le1}
	\bigl|\langle g_\alpha(x)^{-1/2}\omega_\alpha(x),\xi\rangle\bigr|
	=\bigl|g_\alpha(x)^{-1/2}\omega_\alpha(x)\bigr|,
	\]
	where we set $\xi=g_\alpha(x)^{1/2}v_\alpha$.
	We call a measurable one-form $\omega$ locally integrable if
	$|\omega|_{g^{-1}}\in L^1_{\mathrm{loc}}(M,\mu_g)$.
	By \eqref{ellip} and \eqref{riem-vol}, this is equivalent to
	$\omega_{\alpha,i}\in L^1_{\mathrm{loc}}(\mathbb R^n)$ for every
	$\alpha\in\Lambda$ and every $i=1,\ldots,n$.
	
	We introduce the weak differential of a function in local
	coordinates (see also \cite[\S3.2]{KangasniemiPrywes2025}
	for differential forms on Lipschitz manifolds).
	
	\begin{defn}[Weak differential]\label{def:weak-differential}
		\normalfont
		Let $f\in L^1_{\mathrm{loc}}(M,\mu_g)$.
		We say that a locally integrable one-form $\omega$ on $M$
		is the \emph{weak differential} of $f$ if, for every
		$\alpha\in\Lambda$ and every $i=1,\ldots,n$,
		\begin{equation}\label{eq:chart-weak-differential}
			\int_{\mathbb R^n} f_\alpha\,\partial_i\varphi\,dx
			=
			-\int_{\mathbb R^n}\omega_{\alpha,i}\,\varphi\,dx
			\qquad\text{for every }\varphi\in C_c^\infty(\mathbb R^n).
		\end{equation}
	\end{defn}
	
	By \eqref{ellip} and \eqref{riem-vol}, each $f_\alpha$ belongs to
	$L^1_{\mathrm{loc}}(\mathbb R^n)$. Hence
	\eqref{eq:chart-weak-differential} gives
	$f_\alpha\in W^{1,1}_{\mathrm{loc}}(\mathbb R^n)$ and
	$\omega_{\alpha,i}=\partial_i f_\alpha$ almost everywhere for
	each $i$. By \eqref{riem-vol} and the countability of the atlas,
	the weak differential, when it exists, is unique up to a
	$\mu_g$-null set. We denote it by $df$.
	
	Conversely, suppose that
	$f_\alpha\in W^{1,1}_{\mathrm{loc}}(\mathbb R^n)$ for every
	$\alpha\in\Lambda$. Let $Df_\alpha$ denote its Euclidean weak
	gradient, regarded as a column vector.
	For $p\in U_\alpha\cap U_\beta$, write $x=\phi_\alpha(p)$ and
	$y=\phi_\beta(p)$. Applying the Sobolev chain rule locally to
	$f_\alpha=f_\beta\circ(\phi_\beta\circ\phi_\alpha^{-1})$
	, we obtain
	\begin{equation}\label{eq:differential-coordinate-change}
		Df_\beta(y)
		=J_{\alpha\beta}(x)^{-\mathsf T}Df_\alpha(x)
		\qquad\text{for almost all }p\in U_\alpha\cap U_\beta.
	\end{equation}
	Using \eqref{eq:differential-coordinate-change} and
	$v_\beta=J_{\alpha\beta}(x)v_\alpha$, we obtain
	\begin{equation}\label{eq:weak-differential-chart-independence}
		\langle Df_\beta(y),v_\beta\rangle
		=\bigl\langle J_{\alpha\beta}(x)^{-\mathsf T}Df_\alpha(x),
		J_{\alpha\beta}(x)v_\alpha\bigr\rangle
		=\langle Df_\alpha(x),v_\alpha\rangle.
	\end{equation}
	Since the atlas is countable,
	\eqref{eq:weak-differential-chart-independence} holds on all chart
	overlaps outside a single $\mu_g$-null set. Thus we may define
	\[
	df(p)(v):=\langle Df_\alpha(x),v_\alpha\rangle,
	\qquad x=\phi_\alpha(p),\quad\alpha\in\Lambda(p).
	\]
	
	Whenever $df$ exists, we define the \emph{weak Riemannian gradient}
	$\nabla_g f$ by
	\[
	g(p)\bigl(\nabla_g f(p),v\bigr)=df(p)(v)
	\qquad\text{for every }v\in T_pM
	\]
	at $\mu_g$-almost every $p\in M^\ast$.
	For almost all $p\in U_\alpha$, writing $x=\phi_\alpha(p)$,
	we have
	\[
	\bigl\langle g_\alpha(x)(\nabla_g f(p))_\alpha,v_\alpha\bigr\rangle
	=\langle Df_\alpha(x),v_\alpha\rangle
	\qquad\text{for every }v_\alpha\in\mathbb R^n.
	\]
	Thus
	\[
	(\nabla_g f(p))_\alpha=g_\alpha(x)^{-1}Df_\alpha(x).
	\]
	Observe that
	\begin{equation}\label{eq:weak-differential-coordinate-norm}
		\begin{aligned}
			|\nabla_g f|_g^2(p)
			&=g_\alpha(x)\bigl((\nabla_g f(p))_\alpha,
			(\nabla_g f(p))_\alpha\bigr)\\
			&=\bigl\langle g_\alpha(x)(\nabla_g f(p))_\alpha,
			(\nabla_g f(p))_\alpha\bigr\rangle\\
			&=\bigl\langle Df_\alpha(x),
			g_\alpha(x)^{-1}Df_\alpha(x)\bigr\rangle\\
			&=\bigl|g_\alpha(x)^{-1/2}Df_\alpha(x)\bigr|^2\\
			&=|df|_{g^{-1}}^2(p).
		\end{aligned}
	\end{equation}
	Since the classical and weak derivatives of a locally Lipschitz
	function coincide almost everywhere, the above definitions extend
	those in \cite[Appendix]{Radmacher}.
	
	We next recall the notion of a local diffusion from
	\cite[\S4.3]{Radmacher}.
	We call a measurable symmetric matrix field $A$ on $\mathbb R^n$
	a \emph{local diffusion} if, for every $m\in\mathbb N$, there
	exists $\lambda_m\in(0,1]$ such that, for almost every
	$x\in B(0,m)$,
	\begin{equation}\label{eq:diffusion-local-ellipticity}
		\lambda_m|\xi|^2
		\le \langle A(x)\xi,\xi\rangle
		\le \lambda_m^{-1}|\xi|^2
		\qquad\text{for all }\xi\in\mathbb R^n.
	\end{equation}
	The intrinsic distance associated with $A$ is given by
	\[
	d_A(x,y)
	:=
	\sup\left\{
	|u(x)-u(y)| :
	u\in\lip_{\loc}(\R^n),\
	|\sqrt A\,Du|\le 1 \ \text{a.e. in }\R^n
	\right\},
	\qquad x,y\in\R^n.
	\]
	We write
	\[
	g_A=A^{-1},
	\qquad
	d\mu_{g_A}=d\mu_A=\sqrt{\det A^{-1}}\,dx.
	\]
	
	Recall that a local diffusion $A$ enjoys the Rademacher property if
	\begin{equation}\label{rad}
		\lip_{d_A}u=|\sqrt A\,Du|
		\qquad\text{almost everywhere}
	\end{equation}
	for all $u\in\lip(\mathbb R^n)$.
	
	In particular, by \eqref{ellip}, for every $\alpha\in\Lambda$,
	$A=g_\alpha^{-1}$ is a local diffusion and
	\[
	d_A=d_{g_\alpha}
	\qquad\text{and}\qquad
	\mu_A=\mu_{g_\alpha}.
	\]
	\subsection{Cheeger energy, weak upper gradients and approximate limits}
	
	We next recall the definitions used for $W^{1,p}_{\mathrm{Ch}}$
	and $W^{1,p}_{\mathrm{UG}}$. Fix $1<p<\infty$ and let $q=p/(p-1)$.
	We write $\operatorname{Lip}_b(M,d_g)$ for the space of bounded
	Lipschitz functions on $(M,d_g)$.
	
	\begin{defn}[$p$-Cheeger energy]\label{def:p-cheeger-energy}
		\normalfont
		For $f\in L^p(M,\mathcal H^n_{d_g})$, we define
		\[
		\operatorname{Ch}_p(f)
		:=\inf_{(f_k)}\liminf_{k\to\infty}\frac1p
		\int_M\bigl(\operatorname{Lip}_{d_g}f_k\bigr)^p
		\,d\mathcal H^n_{d_g},
		\]
		where the infimum is taken over all sequences $(f_k)$ in
		$\operatorname{Lip}_b(M,d_g)\cap L^p(M,\mathcal H^n_{d_g})$
		converging to $f$ in $L^p(M,\mathcal H^n_{d_g})$.
	\end{defn}
	
	See \cite[Theorem~7.4 and \S8.2]{AGS2013} for the relation between
	the relaxation of slopes in Definition~\ref{def:p-cheeger-energy}
	and the relaxation of upper gradients in \cite[\S2]{Cheeger1999}.
	
	For the definition of $p$-weak upper gradients in terms of the
	$p$-modulus of curve families and the corresponding Newtonian
	spaces, see \cite[\S2]{KoskelaMacManus1998} and
	\cite[\S2]{Shanmugalingam2000}, respectively.
	
	Here we use the integral formulation in terms of $q$-test plans
	(see \cite[Definitions~2.3 and~2.4]{GigliNobili2022}).
	For each $t\in[0,1]$, let $e_t:C([0,1];M)\to M$ be the
	evaluation map given by $e_t(\gamma)=\gamma(t)$.
	
	\begin{defn}\label{def:test-plan}
		\normalfont
		A Borel probability measure $\pi$ on $C([0,1];M)$ is a
		\emph{$q$-test plan} on $(M,d_g,\mu_g)$ if it satisfies
		the following two conditions.
		\begin{enumerate}
			\item[\textup{(i)}]
			There exists $C_\pi>0$ such that
			\[
			(e_t)_\#\pi\le C_\pi\mu_g
			\qquad\text{for every }t\in[0,1].
			\]
			
			\item[\textup{(ii)}]
			The mean $q$-energy is finite,
			\[
			\int_{C([0,1];M)}\int_0^1
			|\dot\gamma|_{d_g}^{\,q}(t)\,dt\,d\pi(\gamma)<\infty,
			\]
			where the inner integral is understood to be $+\infty$
			if $\gamma$ is not absolutely continuous.
		\end{enumerate}
	\end{defn}
	
	We refer to condition~\textup{(i)} as bounded compression.
	By condition~\textup{(ii)}, every $q$-test plan $\pi$ satisfies
	$
	\pi\bigl(\operatorname{AC}([0,1];(M,d_g))\bigr)=1.
	$
	\begin{defn}\label{def:p-weak-upper-gradient}
		\normalfont
		Let $f:M\to\mathbb R$ be a Borel function.
		We call a nonnegative Borel function $G\in L^p(M,\mu_g)$
		a \emph{$p$-weak upper gradient} of $f$ if, for every
		$q$-test plan $\pi$ on $(M,d_g,\mu_g)$,
		\begin{equation}\label{eq:p-weak-upper-gradient-integral}
			\int_{C([0,1];M)}
			|f(\gamma(1))-f(\gamma(0))|\,d\pi(\gamma)
			\le
			\int_{C([0,1];M)}\int_0^1
			G(\gamma(t))\,|\dot\gamma|_{d_g}(t)\,dt\,d\pi(\gamma).
		\end{equation}
	\end{defn}
	
	By bounded compression and Tonelli's theorem,
	\eqref{eq:p-weak-upper-gradient-integral} is independent of
	the choice of Borel representatives of $f$ and $G$.
	For $f\in W^{1,p}_{\mathrm{UG}}(M,d_g,\mu_g)$, the minimal
	$p$-weak upper gradient $|Df|_{\mathrm{w},p}$ satisfies
	\[
	|Df|_{\mathrm{w},p}\le G
	\qquad\text{$\mu_g$-almost everywhere on }M
	\]
	for every $p$-weak upper gradient $G$ of $f$.
	
	\begin{rem}\label{rem:p-weak-upper-gradient-curvewise}
		\normalfont
		Ambrosio, Gigli, and Savar\'e~\cite[Definitions~4.6 and~4.8]{AGS2013}
		formulate the weak upper gradient condition along curves.
		In our notation, their condition is that, for every $q$-test
		plan $\pi$ on $(M,d_g,\mu_g)$,
		\begin{equation}\label{eq:p-weak-upper-gradient-curvewise}
			|f(\gamma(1))-f(\gamma(0))|
			\le \int_0^1 G(\gamma(t))\,|\dot\gamma|_{d_g}(t)\,dt
			\qquad\text{for $\pi$-almost every curve }\gamma.
		\end{equation}
		For $G\in L^p(M,\mu_g)$, this is equivalent to
		\eqref{eq:p-weak-upper-gradient-integral}.
		
		Indeed, integrating \eqref{eq:p-weak-upper-gradient-curvewise}
		with respect to $\pi$ gives
		\eqref{eq:p-weak-upper-gradient-integral}.
		Conversely, assume that \eqref{eq:p-weak-upper-gradient-integral}
		holds for every $q$-test plan, and fix one such plan $\pi$.
		Suppose that \eqref{eq:p-weak-upper-gradient-curvewise} fails
		on a Borel set $\Gamma\subset C([0,1];M)$ with $\pi(\Gamma)>0$.
		Then, for every $\gamma\in\Gamma$,
		\begin{equation}\label{eq:p-weak-upper-gradient-curvewise-failure}
			|f(\gamma(1))-f(\gamma(0))|
			> \int_0^1 G(\gamma(t))\,|\dot\gamma|_{d_g}(t)\,dt.
		\end{equation}
		
		By \cite[(2.2)]{GigliNobili2022}, the normalized restriction
		$\pi_\Gamma:=\pi|_\Gamma/\pi(\Gamma)$ is a $q$-test plan.
		Applying \eqref{eq:p-weak-upper-gradient-integral} to $\pi_\Gamma$
		and multiplying by $\pi(\Gamma)$, we obtain
		\begin{equation}\label{eq:p-weak-upper-gradient-integral-on-gamma}
			\int_\Gamma |f(\gamma(1))-f(\gamma(0))|\,d\pi(\gamma)
			\le \int_\Gamma\int_0^1
			G(\gamma(t))\,|\dot\gamma|_{d_g}(t)\,dt\,d\pi(\gamma).
		\end{equation}
		Moreover, by H\"older's inequality and bounded compression,
		\[
		\begin{aligned}
			&\int_\Gamma\int_0^1
			G(\gamma(t))\,|\dot\gamma|_{d_g}(t)\,dt\,d\pi(\gamma)\\
			&\quad\le
			\left(\int_\Gamma\int_0^1
			G(\gamma(t))^p\,dt\,d\pi(\gamma)\right)^{1/p}
			\left(\int_\Gamma\int_0^1
			|\dot\gamma|_{d_g}^{\,q}(t)\,dt\,d\pi(\gamma)\right)^{1/q}\\
			&\quad\le C_\pi^{1/p}\|G\|_{L^p(M,\mu_g)}
			\left(\int_\Gamma\int_0^1
			|\dot\gamma|_{d_g}^{\,q}(t)\,dt\,d\pi(\gamma)\right)^{1/q}
			<\infty.
		\end{aligned}
		\]
		Since $\pi(\Gamma)>0$ and both integrals are finite,
		integrating \eqref{eq:p-weak-upper-gradient-curvewise-failure}
		over $\Gamma$ contradicts
		\eqref{eq:p-weak-upper-gradient-integral-on-gamma}.
		Hence \eqref{eq:p-weak-upper-gradient-curvewise} holds for
		$\pi$-almost every curve $\gamma$.
	\end{rem}
	
	Finally, we recall the notions of approximate limit and approximate
	upper limit used in the definition of $W^{1,p}_{\mathrm{ap}}$ and
	in the proof of Theorem~\ref{thm:sobolev-equivalence}.
	
	Let $(X,d,\mu)$ be a metric measure space and let $x\in X$ satisfy
	$0<\mu(B_d(x,r))<\infty$ for all sufficiently small $r>0$.
	We say that a measurable set $E\subset X$ has density zero
	\textup{(resp.\ one)} at $x$ if
	\[
	\lim_{r\downarrow0}
	\frac{\mu(E\cap B_d(x,r))}{\mu(B_d(x,r))}
	=0
	\qquad\text{\textup{(resp.\ $1$)}}.
	\]
	
	For a measurable function $u:X\to\mathbb R$, we write
	\[
	\operatorname*{ap\,lim}_{y\to x}u(y)=a
	\]
	if $\{y\in X:|u(y)-a|>\varepsilon\}$ has density zero at $x$
	for every $\varepsilon>0$.
	We define the approximate upper limit of $u$ at $x$ by
	\begin{equation}\label{eq:euclidean-approximate-upper-limit}
		\operatorname*{ap\,limsup}_{y\to x}u(y)
		:=\inf\bigl\{a\in\mathbb R:
		\{y\in X:u(y)>a\}\text{ has density zero at }x\bigr\},
	\end{equation}
	with the convention $\inf\varnothing=+\infty$.
	
	For a Borel function $f:X\to\mathbb R$, the approximate pointwise
	Lipschitz constant at $x$ (see also \cite[\S2.1]{GigliNobili2022})
	is given by
	\[
	\operatorname{ap.Lip}_d f(x)
	:=\operatorname*{ap\,limsup}_{\substack{y\to x\\y\ne x}}
	\frac{|f(y)-f(x)|}{d(x,y)}.
	\]
	
	\section{Proof of Theorem~\ref{thm:curve-speeds}}
	\label{sec:proof-test-plan-speed}
	For a local diffusion $A$ on $\R^n$, we recall the following
	comparison between $d_A$ and the Euclidean distance.
	By \cite[Lemma~6.1]{Radmacher} applied to $g=A^{-1}$,
	for every $m\in\mathbb N$ we have
	\begin{equation}\label{eq:local-diffusion-distance-comparison}
		\sqrt{\lambda_{3m}}\,|x-y|
		\le d_A(x,y)
		\le \frac{|x-y|}{\sqrt{\lambda_m}}
		\qquad\text{for all }x,y\in B(0,m),
	\end{equation}
	where $\lambda_m$ is given by
	\eqref{eq:diffusion-local-ellipticity}.
	\begin{lem}\label{lem:local-diffusion-test-plan-speed}
		Let $A$ be a local diffusion on $\R^n$.
		The following are equivalent.
		\begin{enumerate}
			\item[\textup{(i)}]
			For almost every $x\in\R^n$, every $\varepsilon>0$,
			and every Lipschitz curve
			$\gamma:(-\varepsilon,\varepsilon)\to\R^n$
			with $\gamma(0)=x$ that is differentiable at $0$,
			\begin{equation}\label{eq:diffusion-curve-speed}
				|\dot\gamma|_{d_A}(0)
				:=\lim_{s\to0}\frac{d_A(\gamma(s),\gamma(0))}{|s|}
				=\bigl|\sqrt{A^{-1}(x)}\,\dot\gamma(0)\bigr|.
			\end{equation}
			
			\item[\textup{(ii)}]
			For every $2$-test plan $\pi$ on $(\R^n,d_A,\mu_A)$,
			$\pi$-almost every absolutely continuous curve
			$\gamma:[0,1]\to(\R^n,d_A)$ satisfies
			\begin{equation}\label{eq:local-diffusion-test-plan-speed}
				|\dot\gamma|_{d_A}(t)
				=
				\bigl|\sqrt{A^{-1}(\gamma(t))}\,\dot\gamma(t)\bigr|
				\qquad\text{for almost every }t\in(0,1).
			\end{equation}
		\end{enumerate}
	\end{lem}
	\begin{proof}
		Assume \textup{(i)}. Since \textup{(i)} is precisely
		condition~\textup{(v)} of \cite[Theorem~1.3]{Radmacher},
		by \cite[Corollary~4.12]{Radmacher},
		condition~\textup{(iii)} of \cite[Theorem~1.3]{Radmacher}
		holds. Thus there exists a Lebesgue-null Borel set
		$N\subset\R^n$ such that, for every $x\in\R^n\setminus N$,
		\begin{equation}\label{eq:local-diffusion-distance-expansion}
			d_A(x,x+h)=\bigl|\sqrt{A^{-1}(x)}\,h\bigr|+o(|h|)
			\qquad\text{as }h\to0.
		\end{equation}
		
		Let $\pi$ be an arbitrary $2$-test plan on $(\R^n,d_A,\mu_A)$.
		By Definition~\ref{def:test-plan}\textup{(i)}, we have
		$0\le (e_t)_\#\pi(N)\le C_\pi\,\mu_A(N)=0$
		for every $t\in[0,1]$.
		By Tonelli's theorem,
		\[
		\int_{C([0,1];\R^n)}\!\int_0^1
		\mathbf{1}_N(\gamma(t))\,dt\,d\pi(\gamma)
		= \int_0^1\!\int_{C([0,1];\R^n)}
		\mathbf{1}_N(e_t(\gamma))\,d\pi(\gamma)\,dt
		= \int_0^1 (e_t)_\#\pi(N)\,dt = 0.
		\]
		Hence, for $\pi$-almost every absolutely continuous curve $\gamma$,
		\[
		\mathcal L^1\bigl(\{t\in(0,1):\gamma(t)\in N\}\bigr)
		= \int_0^1 \mathbf{1}_N(\gamma(t))\,dt = 0.
		\]
		Thus $\gamma(t)\notin N$ for almost every $t\in(0,1)$
		along each such curve.
		
		Fix such a curve $\gamma$. Choose $m\in\mathbb N$ such that
		$\gamma([0,1])\subset B(0,m)$.
		By \eqref{eq:local-diffusion-distance-comparison}, we have
		\[
		|\gamma(t)-\gamma(s)|
		\le \frac{1}{\sqrt{\lambda_{3m}}}
		d_A(\gamma(t),\gamma(s))
		\qquad\text{for all }s,t\in[0,1].
		\]
		Thus $\gamma\in\operatorname{AC}([0,1];\R^n)$.
		Hence, for almost every $t\in(0,1)$, we have
		$\gamma(t)\notin N$ and
		\[
		\gamma(t+s)-\gamma(t)=s\dot\gamma(t)+o(|s|)
		\qquad\text{as }s\to0.
		\]
		For each such $t$, take $x=\gamma(t)$ and
		$h=\gamma(t+s)-\gamma(t)$ in
		\eqref{eq:local-diffusion-distance-expansion}.
		Since $|h|=O(|s|)$, we obtain
		\[
		d_A(\gamma(t+s),\gamma(t))
		=
		|s|\bigl|\sqrt{A^{-1}(\gamma(t))}\,\dot\gamma(t)\bigr|
		+o(|s|).
		\]
		Dividing by $|s|$ and letting $s\to0$ gives
		\eqref{eq:local-diffusion-test-plan-speed}.
		
		Conversely, assume \textup{(ii)}.
		By \cite[Corollary~4.12]{Radmacher}, to prove \textup{(i)},
		it suffices to verify condition~\textup{(iv)} of
		\cite[Theorem~1.3]{Radmacher}.
		To this end, we show that, for each $m\in\mathbb N$, there exists
		a Lebesgue-null set $N_m\subset B(0,m)$ such that, for every
		$x\in B(0,m)\setminus N_m$ and every $\omega\in S^{n-1}$,
		\begin{equation}\label{eq:local-diffusion-directional-tangency}
			\lim_{r\downarrow0}
			\left|
			\frac{d_A(x,x+r\omega)}{r}
			-\bigl|\sqrt{A^{-1}(x)}\,\omega\bigr|
			\right|=0.
		\end{equation}
		
		Fix $m\in\mathbb N$ and $\omega\in S^{n-1}$.
		We first prove \eqref{eq:local-diffusion-directional-tangency}
		for the fixed direction $\omega$ at almost every $x\in B(0,m)$.
		Set $B=B(0,m+1)$ and
		$\nu_B:=\frac{\mathcal L^n\!\restriction_B}{\mathcal L^n(B)}$.
		For $z\in B$, define
		\[
		\gamma_z(t)=z+t\omega,\qquad t\in[0,1],
		\qquad
		\pi=(z\mapsto\gamma_z)_\#\nu_B.
		\]
		We verify that $\pi$ is a $2$-test plan on $(\R^n,d_A,\mu_A)$.
		For every Borel set $E\subset\R^n$ and every $t\in[0,1]$, we have
		\[
		\begin{aligned}
			(e_t)_\#\pi(E)
			&=\nu_B(E-t\omega)
			=\frac{\mathcal L^n(B\cap(E-t\omega))}{\mathcal L^n(B)}\\
			&=\frac{\mathcal L^n((B+t\omega)\cap E)}{\mathcal L^n(B)}
			\le\frac{\mu_A(E)}
			{\lambda_{m+2}^{n/2}\mathcal L^n(B)},
		\end{aligned}
		\]
		where the inequality follows from $B+t\omega\subset B(0,m+2)$
		and \eqref{eq:diffusion-local-ellipticity}.
		Moreover, by \eqref{eq:local-diffusion-distance-comparison},
		each $\gamma_z$ is $d_A$-Lipschitz and
		$|\dot\gamma_z|_{d_A}(t)\le\lambda_{m+2}^{-1/2}$
		for every $z\in B$ and almost every $t\in(0,1)$. Hence
		\[
		\int_{C([0,1];\R^n)}\!\int_0^1
		|\dot\gamma|_{d_A}^2(t)\,dt\,d\pi(\gamma)
		=\int_B\!\int_0^1
		|\dot\gamma_z|_{d_A}^2(t)\,dt\,d\nu_B(z)
		\le \lambda_{m+2}^{-1}<\infty.
		\]
		Thus $\pi$ is a $2$-test plan by Definition~\ref{def:test-plan}.
		
		By \textup{(ii)} and the definition of $\pi$, there exists
		a Lebesgue-null set $Z\subset B$ such that, for each
		$z\in B\setminus Z$, there exists a null set
		$T_z\subset(0,1)$ satisfying
		\begin{equation}\label{eq:local-diffusion-translated-curve-speed}
			\lim_{s\to0}\frac{d_A(z+t\omega,z+(t+s)\omega)}{|s|}
			=\bigl|\sqrt{A^{-1}(z+t\omega)}\,\omega\bigr|
		\end{equation}
		for every $t\in(0,1)\setminus T_z$.
		Let $F\subset B\times(0,1)$ be the measurable set of pairs
		$(z,t)$ for which \eqref{eq:local-diffusion-translated-curve-speed}
		fails. For every $z\in B\setminus Z$, we have
		$\{t:(z,t)\in F\}\subset T_z$.
		Since $\mathcal L^1(T_z)=0$ and $\mathcal L^n(Z)=0$,
		we apply Tonelli's theorem to $\mathbf{1}_F$ and obtain
		\[
		\int_0^1 \mathcal L^n\bigl(\{z\in B:(z,t)\in F\}\bigr)\,dt
		=\int_B \mathcal L^1\bigl(\{t\in(0,1):(z,t)\in F\}\bigr)\,dz=0.
		\]
		It follows that
		\[
		\mathcal L^n\bigl(\{z\in B:(z,t)\in F\}\bigr)=0
		\qquad\text{for almost every }t\in(0,1).
		\]
		Fix one such $t_0$. Then
		\eqref{eq:local-diffusion-translated-curve-speed} holds
		at $t_0$ for almost every $z\in B$. Setting $x=z+t_0\omega$
		and using $B(0,m)\subset B+t_0\omega$, we obtain
		\begin{equation}\label{eq:local-diffusion-fixed-direction}
			\lim_{r\downarrow0}\frac{d_A(x,x+r\omega)}{r}
			=
			\bigl|\sqrt{A^{-1}(x)}\,\omega\bigr|
			\qquad\text{for almost every }x\in B(0,m).
		\end{equation}
		
		Let $D\subset S^{n-1}$ be countable and dense.
		For each $\eta\in D$, by
		\eqref{eq:local-diffusion-fixed-direction}, choose a
		Lebesgue-null set $E_{m,\eta}\subset B(0,m)$ such that
		\[
		\lim_{r\downarrow0}\frac{d_A(x,x+r\eta)}{r}
		=\bigl|\sqrt{A^{-1}(x)}\,\eta\bigr|
		\qquad\text{for every }x\in B(0,m)\setminus E_{m,\eta}.
		\]
		Set
		\[
		N_m:=\bigcup_{\eta\in D}E_{m,\eta}.
		\]
		Since $D$ is countable, $N_m$ is Lebesgue null.
		At every $x\in B(0,m)\setminus N_m$, the above limit holds
		for every $\eta\in D$.
		
		Fix $x\in B(0,m)\setminus N_m$ and $\omega\in S^{n-1}$.
		For every $\eta\in D$ and $0<r<1$, by the triangle inequality
		and \eqref{eq:local-diffusion-distance-comparison}, we have
		\[
		\left|
		\frac{d_A(x,x+r\omega)}{r}
		-\frac{d_A(x,x+r\eta)}{r}
		\right|
		\le \frac{d_A(x+r\omega,x+r\eta)}{r}
		\le \frac{|\omega-\eta|}{\sqrt{\lambda_{m+1}}}.
		\]
		For each $\eta\in D$ and $0<r<1$, the triangle inequality gives
		\[
		\begin{aligned}
			&\left|
			\frac{d_A(x,x+r\omega)}{r}
			-\bigl|\sqrt{A^{-1}(x)}\,\omega\bigr|
			\right|\\
			&\quad\le
			\left|
			\frac{d_A(x,x+r\omega)}{r}
			-\frac{d_A(x,x+r\eta)}{r}
			\right|\\
			&\qquad+
			\left|
			\frac{d_A(x,x+r\eta)}{r}
			-\bigl|\sqrt{A^{-1}(x)}\,\eta\bigr|
			\right|\\
			&\qquad+
			\left|
			\bigl|\sqrt{A^{-1}(x)}\,\eta\bigr|
			-\bigl|\sqrt{A^{-1}(x)}\,\omega\bigr|
			\right|.
		\end{aligned}
		\]
		Taking the limit superior as $r\downarrow0$, we obtain
		\[
		\limsup_{r\downarrow0}
		\left|\frac{d_A(x,x+r\omega)}{r}
		-\bigl|\sqrt{A^{-1}(x)}\,\omega\bigr|\right|
		\le \frac{|\omega-\eta|}{\sqrt{\lambda_{m+1}}}
		+\bigl|\sqrt{A^{-1}(x)}\,(\omega-\eta)\bigr|.
		\]
		Letting $\eta\to\omega$ in $D$, we obtain
		\eqref{eq:local-diffusion-directional-tangency}
		for every $x\in B(0,m)\setminus N_m$ and every
		$\omega\in S^{n-1}$.
		Since $m\in\mathbb N$ is arbitrary and
		$\mathcal L^n(\bigcup_{m=1}^\infty N_m)=0$,
		condition~\textup{(iv)} of \cite[Theorem~1.3]{Radmacher}
		holds.
	\end{proof}
	
	\begin{lem}\label{lem:test-plan-speed-localization}
		The following statements are equivalent.
		\begin{enumerate}
			\item[\textup{(i)}]
			Condition~\textup{(iv)} of Theorem~\ref{thm:curve-speeds} holds.
			
			\item[\textup{(ii)}]
			For every $\alpha\in\Lambda$ and every $2$-test plan $\pi$ on
			$(\R^n,d_{g_\alpha},\mu_{g_\alpha})$,
			$\pi$-almost every absolutely continuous curve satisfies
			\eqref{eq:local-diffusion-test-plan-speed} with $A=g_\alpha^{-1}$.
		\end{enumerate}
	\end{lem}
	
	\begin{proof}
		Assume \textup{(i)}. To prove \textup{(ii)}, fix $\alpha\in\Lambda$
		and let $\pi$ be a $2$-test plan on $(\R^n,d_{g_\alpha},\mu_{g_\alpha})$.
		It suffices to show that, for $\pi$-almost every absolutely continuous curve $\sigma$,
		\begin{equation}\label{eq:coordinate-test-plan-speed-identity}
			|\dot\sigma|_{d_{g_\alpha}}(t)
			=\bigl|\sqrt{g_\alpha(\sigma(t))}\,\dot\sigma(t)\bigr|
			\qquad\text{for almost every }t\in(0,1).
		\end{equation}
		For each $\sigma\in C([0,1];\R^n)$, write
		$\gamma=\phi_\alpha^{-1}\circ\sigma$.
		Set $\widetilde\pi:=(\sigma\mapsto\phi_\alpha^{-1}\circ\sigma)_\#\pi$.
		Thus, for every Borel set $\Gamma\subset C([0,1];M)$,
		\[
		\widetilde\pi(\Gamma)
		=\pi\bigl(\{\sigma\in C([0,1];\R^n):\phi_\alpha^{-1}\circ\sigma\in\Gamma\}\bigr).
		\]
		
		We prove \eqref{eq:coordinate-test-plan-speed-identity} in two steps.
		
		\smallskip
		\noindent
		\textbf{Step 1.}
		We show that $\widetilde\pi$ is a $2$-test plan
		on $(M,d_g,\mu_g)$.
		
		We first check condition~\textup{(i)} of
		Definition~\ref{def:test-plan}.
		For every $t\in[0,1]$ and every Borel set $E\subset M$, we have
		\begin{equation}\label{eq:manifold-test-plan-compression}
			\begin{aligned}
				(e_t)_\#\widetilde\pi(E)
				&=\widetilde\pi\bigl(\{\gamma:\gamma(t)\in E\}\bigr)\\
				&=\pi\bigl(\{\sigma:\sigma(t)\in\phi_\alpha(E\cap U_\alpha)\}\bigr)\\
				&=(e_t)_\#\pi\bigl(\phi_\alpha(E\cap U_\alpha)\bigr)\\
				&\le C_\pi\,\mu_{g_\alpha}\bigl(\phi_\alpha(E\cap U_\alpha)\bigr)
				= C_\pi\,\mu_g(E\cap U_\alpha)\\
				&\le C_\pi\,\mu_g(E),
			\end{aligned}
		\end{equation}
		where we used Definition~\ref{def:test-plan}\,\textup{(i)}
		for $\pi$ and the volume formula \eqref{riem-vol}.
		
		To verify condition~\textup{(ii)} of Definition~\ref{def:test-plan},
		let $\sigma:[0,1]\to(\R^n,d_{g_\alpha})$ be absolutely continuous
		and set $\gamma=\phi_\alpha^{-1}\circ\sigma$.
		By \cite[(6.13)]{Radmacher} and the absolute continuity of $\sigma$,
		there exists a nonnegative $m\in L^1(0,1)$ such that
		\[
		d_g(\gamma(s),\gamma(t))
		\le d_{g_\alpha}(\sigma(s),\sigma(t))
		\le \int_s^t m(r)\,dr
		\qquad\text{for all }0\le s<t\le1.
		\]
		Thus $\gamma\in\operatorname{AC}([0,1];(M,d_g))$.
		Since $\sigma\in\operatorname{AC}([0,1];(\R^n,d_{g_\alpha}))$,
		its metric derivative $|\dot\sigma|_{d_{g_\alpha}}(t)$ exists
		for almost every $t\in(0,1)$. Fix such a $t$.
		By \cite[Lemma~6.4]{Radmacher} and the continuity of
		$\gamma$ at $t$, $\phi_\alpha$ preserves the distance between $\gamma(t)$
		and $\gamma(t+h)$ for all sufficiently small $|h|$. Hence
		\[
		\frac{d_g(\gamma(t+h),\gamma(t))}{|h|}
		=
		\frac{d_{g_\alpha}(\sigma(t+h),\sigma(t))}{|h|}
		\qquad\text{for all sufficiently small }h\ne0.
		\]
		Letting $h\to0$, we obtain
		\begin{equation}\label{eq:chart-metric-speed-identity}
			|\dot\gamma|_{d_g}(t)
			=|\dot\sigma|_{d_{g_\alpha}}(t).
		\end{equation}
		Using this equality and the definition of $\widetilde\pi$, we obtain
		\[
		\int_{C([0,1];M)}\!\int_0^1 |\dot\gamma|_{d_g}^2(t)\,dt\,d\widetilde\pi(\gamma)
		=
		\int_{C([0,1];\R^n)}\!\int_0^1 |\dot\sigma|_{d_{g_\alpha}}^2(t)\,dt\,d\pi(\sigma)
		<\infty.
		\]
		Together with \eqref{eq:manifold-test-plan-compression}, this shows
		that $\widetilde\pi$ is a $2$-test plan on $(M,d_g,\mu_g)$.
		
		\smallskip
		\noindent
		\textbf{Step 2.}
		We apply \textup{(i)} to $\widetilde\pi$ to prove
		\eqref{eq:coordinate-test-plan-speed-identity}.
		
		Since $\mu_g(M\setminus M^\ast)=0$, choose a Borel set
		$N\supset M\setminus M^\ast$ with $\mu_g(N)=0$.
		By \eqref{eq:manifold-test-plan-compression}, for every $t\in[0,1]$
		we have $(e_t)_\#\widetilde\pi(N)\le C_\pi\mu_g(N)=0$.
		Applying Tonelli's theorem, we obtain
		\begin{equation}\label{eq:test-plan-avoid-null-set}
			\begin{aligned}
				\int_{C([0,1];M)}
				\mathcal L^1\bigl(\{t\in(0,1):\gamma(t)\in N\}\bigr)
				\,d\widetilde\pi(\gamma)
				&=\int_0^1\!\int_{C([0,1];M)}
				\mathbf 1_N(\gamma(t))\,d\widetilde\pi(\gamma)\,dt\\
				&=\int_0^1(e_t)_\#\widetilde\pi(N)\,dt=0.
			\end{aligned}
		\end{equation}
		Thus, for $\widetilde\pi$-almost every absolutely continuous
		curve $\gamma$, we have
		\[
		\mathcal L^1\bigl(\{t\in(0,1):\gamma(t)\in N\}\bigr)=0.
		\]
		In particular, $\gamma(t)\in M^\ast$ for almost every
		$t\in(0,1)$.
		
		By the definition of $\widetilde\pi$, for $\pi$-almost every
		absolutely continuous curve $\sigma:[0,1]\to(\R^n,d_{g_\alpha})$,
		the curve $\gamma=\phi_\alpha^{-1}\circ\sigma$ satisfies
		\[
		\gamma(t)\in M^\ast
		\qquad\text{for almost every }t\in(0,1).
		\]
		
		Fix such a $\sigma$ and let $m$ be as in Step~1.
		Choose $R\in\mathbb N$ such that $\sigma([0,1])\subset B(0,R)$.
		By \eqref{eq:local-diffusion-distance-comparison} with
		$A=g_\alpha^{-1}$, for all $0\le s<t\le1$ we have
		\[
		|\sigma(t)-\sigma(s)|
		\le \frac{d_{g_\alpha}(\sigma(t),\sigma(s))}
		{\sqrt{\lambda_{\alpha,3R}}}
		\le \frac{1}{\sqrt{\lambda_{\alpha,3R}}}
		\int_s^t m(r)\,dr.
		\]
		Thus $\sigma\in\operatorname{AC}([0,1];\R^n)$ and hence
		$\sigma$ is differentiable for almost every $t\in(0,1)$.
		Since $\gamma(t)\in M^\ast$ for almost every $t\in(0,1)$
		and $\phi_\alpha\circ\gamma=\sigma$, it follows that
		\[
		(\dot\gamma(t))_\alpha=\dot\sigma(t)
		\qquad\text{for almost every }t\in(0,1).
		\]
		
		Finally, applying \textup{(i)} to $\widetilde\pi$ and using
		the definition of $\widetilde\pi$ together with
		\eqref{eq:chart-metric-speed-identity}, we obtain,
		for $\pi$-almost every absolutely continuous curve $\sigma$,
		\[
		|\dot\sigma|_{d_{g_\alpha}}(t)
		=|\dot\gamma|_{d_g}(t)
		=|\dot\gamma(t)|_{g(\gamma(t))}
		=\bigl|\sqrt{g_\alpha(\sigma(t))}\,\dot\sigma(t)\bigr|
		\]
		for almost every $t\in(0,1)$.
		This proves \textup{(ii)}.
		
		Conversely, assume \textup{(ii)} and let $\pi$ be a $2$-test plan
		on $(M,d_g,\mu_g)$.
		For each $\alpha\in\Lambda$ and each pair of rational numbers
		$0\le a<b\le1$, set
		\[
		\Gamma:=\{\gamma\in C([0,1];M):\gamma([a,b])\subset U_\alpha\}.
		\]
		We claim that, for $\pi$-almost every absolutely continuous curve
		$\gamma\in\Gamma$,
		\begin{equation}\label{eq:manifold-curve-speed-on-interval}
			|\dot\gamma|_{d_g}(s)=|\dot\gamma(s)|_{g(\gamma(s))}
			\qquad\text{for almost every }s\in(a,b).
		\end{equation}
		
		Assuming the claim, let $E_{\alpha,a,b}\subset\Gamma$ be the
		$\pi$-null set of exceptional curves for each such choice of
		$\alpha,a,b$. Set
		\[
		E:=\bigcup_{\alpha\in\Lambda}
		\bigcup_{\substack{a,b\in\mathbb Q\cap[0,1]\\ a<b}}E_{\alpha,a,b}.
		\]
		Since this union is countable, $\pi(E)=0$.
		
		Fix an absolutely continuous curve $\gamma\notin E$ and set
		\[
		\mathcal I_\gamma
		:=\bigl\{(a,b):a,b\in\mathbb Q\cap[0,1],\ a<b,\
		\gamma([a,b])\subset U_\alpha
		\text{ for some }\alpha\in\Lambda\bigr\}.
		\]
		Since $\gamma$ is continuous and $\{U_\alpha\}_{\alpha\in\Lambda}$
		is an open cover of $M$, we have
		\[
		(0,1)=\bigcup_{(a,b)\in\mathcal I_\gamma}(a,b).
		\]
		For each $(a,b)\in\mathcal I_\gamma$, choose $\alpha\in\Lambda$
		such that $\gamma([a,b])\subset U_\alpha$.
		Since $\gamma\notin E_{\alpha,a,b}$, the claim yields
		a Lebesgue null set $N_{a,b}\subset(a,b)$ such that
		\[
		|\dot\gamma|_{d_g}(t)=|\dot\gamma(t)|_{g(\gamma(t))}
		\qquad\text{for every }t\in(a,b)\setminus N_{a,b}.
		\]
		Since $\mathcal I_\gamma$ is countable, we have
		\[
		\mathcal L^1\left(
		\bigcup_{(a,b)\in\mathcal I_\gamma}N_{a,b}
		\right)=0.
		\]
		Consequently, \eqref{eq:ryborz-curve-speed}
		holds for $\gamma$. This proves \textup{(i)}.
		
		It remains to prove the claim. Fix $\alpha,a,b$ as above.
		If $\pi(\Gamma)=0$, the claim is immediate. Assume that
		$\pi(\Gamma)>0$. For each $\gamma\in\Gamma$, set
		\[
		\sigma_\gamma(t):=\phi_\alpha\bigl(\gamma(a+(b-a)t)\bigr),
		\qquad t\in[0,1].
		\]
		Set
		$\widetilde\pi:=(\gamma\mapsto\sigma_\gamma)_\#
		\bigl(\pi|_\Gamma/\pi(\Gamma)\bigr)$.
		Thus, for every Borel set $F\subset C([0,1];\R^n)$,
		\[
		\widetilde\pi(F)
		=\frac{\pi\bigl(\{\gamma\in\Gamma:\sigma_\gamma\in F\}\bigr)}{\pi(\Gamma)}.
		\]
		
		\smallskip
		\noindent
		\textbf{Step 1.} We verify that $\widetilde\pi$ is a $2$-test plan
		on $(\mathbb R^n,d_{g_\alpha},\mu_{g_\alpha})$.
		
		We first check
		condition~\textup{(i)} of Definition~\ref{def:test-plan}.
		For every $t\in[0,1]$ and every Borel set $E\subset\R^n$, writing
		$s=a+(b-a)t$, we have
		\begin{equation}\label{eq:coordinate-test-plan-compression}
			\begin{aligned}
				(e_t)_\#\widetilde\pi(E)
				&=\widetilde\pi\bigl(\{\sigma:\sigma(t)\in E\}\bigr)
				=\frac{\pi\bigl(\{\gamma\in\Gamma:\sigma_\gamma(t)\in E\}\bigr)}{\pi(\Gamma)}\\
				&=\frac{\pi\bigl(\{\gamma\in\Gamma:\gamma(s)\in\phi_\alpha^{-1}(E)\}\bigr)}{\pi(\Gamma)}\\
				&\le\frac{(e_s)_\#\pi\bigl(\phi_\alpha^{-1}(E)\bigr)}{\pi(\Gamma)}
				\le\frac{C_\pi\,\mu_g\bigl(\phi_\alpha^{-1}(E)\bigr)}{\pi(\Gamma)}
				=\frac{C_\pi\,\mu_{g_\alpha}(E)}{\pi(\Gamma)},
			\end{aligned}
		\end{equation}
		where we applied Definition~\ref{def:test-plan}\,\textup{(i)} to $\pi$
		and used \eqref{riem-vol} in the last equality.
		
		To verify condition~\textup{(ii)} of Definition~\ref{def:test-plan},
		let $\gamma\in\Gamma$ be absolutely continuous. Choose a nonnegative
		$m\in L^1(a,b)$ such that
		\begin{equation}\label{eq:manifold-curve-ac-estimate}
			d_g(\gamma(s),\gamma(t))
			\le \int_s^t m(r)\,dr
			\qquad\text{for all }a\le s<t\le b.
		\end{equation}
		
		We first show that
		$\sigma_\gamma\in\operatorname{AC}([0,1];(\R^n,d_{g_\alpha}))$.
		Fix $t\in[0,1]$. By \cite[Lemma~6.4]{Radmacher},
		$\phi_\alpha$ preserves distances on a neighbourhood of
		$\gamma(a+(b-a)t)$. By continuity, there is a relatively open
		interval $I_t\subset[0,1]$ containing $t$ such that
		$\gamma(a+(b-a)r)$ lies in this neighbourhood for every $r\in I_t$.
		Thus, for $u,v\in I_t$ with $u<v$,
		\begin{equation}\label{eq:coordinate-curve-local-ac}
			\begin{aligned}
				d_{g_\alpha}(\sigma_\gamma(u),\sigma_\gamma(v))
				&=d_g\bigl(\gamma(a+(b-a)u),\gamma(a+(b-a)v)\bigr)\\
				&\le \int_{a+(b-a)u}^{a+(b-a)v}m(s)\,ds
				=\int_u^v(b-a)m(a+(b-a)r)\,dr.
			\end{aligned}
		\end{equation}
		
		For arbitrary $0\le u<v\le1$, the Lebesgue number lemma gives
		a partition $u=u_0<\cdots<u_k=v$ such that each $[u_{i-1},u_i]$ lies in one
		of the intervals $I_t$. By the triangle inequality and
		\eqref{eq:coordinate-curve-local-ac}, we obtain
		\begin{equation}\label{eq:coordinate-curve-global-ac}
			\begin{aligned}
				d_{g_\alpha}(\sigma_\gamma(u),\sigma_\gamma(v))
				&\le \sum_{i=1}^k
				d_{g_\alpha}(\sigma_\gamma(u_{i-1}),\sigma_\gamma(u_i))\\
				&\le \sum_{i=1}^k\int_{u_{i-1}}^{u_i}
				(b-a)m(a+(b-a)r)\,dr\\
				&=\int_u^v(b-a)m(a+(b-a)r)\,dr\\
				&\le \int_0^1(b-a)m(a+(b-a)r)\,dr\\
				&=\int_a^b m(s)\,ds<\infty.
			\end{aligned}
		\end{equation}
		Hence $\sigma_\gamma\in\operatorname{AC}([0,1];(\R^n,d_{g_\alpha}))$.
		
		Fix $t\in(0,1)$ and set $s=a+(b-a)t$. By
		\cite[Lemma~6.4]{Radmacher}, $\phi_\alpha$ preserves
		distances on a neighbourhood of $\gamma(s)$. By continuity,
		$\gamma(s+(b-a)h)$ lies in this neighbourhood for all sufficiently
		small $|h|$. Hence, for all sufficiently small $h\ne0$,
		\[
		\frac{d_{g_\alpha}(\sigma_\gamma(t+h),\sigma_\gamma(t))}{|h|}
		=\frac{d_g(\gamma(s+(b-a)h),\gamma(s))}{|h|}
		=(b-a)\frac{d_g(\gamma(s+(b-a)h),\gamma(s))}{|(b-a)h|}.
		\]
		Letting $h\to0$ at points where $|\dot\gamma|_{d_g}(s)$ exists,
		we obtain
		\begin{equation}\label{eq:reparametrized-metric-speed-identity}
			|\dot\sigma_\gamma|_{d_{g_\alpha}}(t)
			=(b-a)|\dot\gamma|_{d_g}(a+(b-a)t)
			\qquad\text{for almost every }t\in(0,1).
		\end{equation}
		Using this identity and the definition of $\widetilde\pi$, we obtain
		\[
		\begin{aligned}
			\int_{C([0,1];\R^n)}\!\int_0^1
			|\dot\sigma|_{d_{g_\alpha}}^2(t)\,dt\,d\widetilde\pi(\sigma)
			&=\frac{1}{\pi(\Gamma)}
			\int_\Gamma\!\int_0^1
			|\dot\sigma_\gamma|_{d_{g_\alpha}}^2(t)\,dt\,d\pi(\gamma)\\
			&=\frac{(b-a)^2}{\pi(\Gamma)}
			\int_\Gamma\!\int_0^1
			|\dot\gamma|_{d_g}^2(a+(b-a)t)\,dt\,d\pi(\gamma)\\
			&=\frac{b-a}{\pi(\Gamma)}
			\int_\Gamma\!\int_a^b
			|\dot\gamma|_{d_g}^2(s)\,ds\,d\pi(\gamma)
			<\infty.
		\end{aligned}
		\]
		Together with \eqref{eq:coordinate-test-plan-compression},
		this shows that $\widetilde\pi$ is a $2$-test plan on
		$(\R^n,d_{g_\alpha},\mu_{g_\alpha})$.
		
		\smallskip
		\noindent
		\textbf{Step 2.} We prove \eqref{eq:manifold-curve-speed-on-interval}.
		Choose a Borel set $N\supset M\setminus M^\ast$ with $\mu_g(N)=0$.
		By Definition~\ref{def:test-plan}\,\textup{(i)}, we have
		$(e_s)_\#\pi(N)\le C_\pi\mu_g(N)=0$ for every $s\in[a,b]$.
		Applying Tonelli's theorem, we obtain
		\[
		\begin{aligned}
			\int_{C([0,1];M)}
			\mathcal L^1\bigl(\{s\in(a,b):\gamma(s)\in N\}\bigr)
			\,d\pi(\gamma)
			&=\int_a^b\!\int_{C([0,1];M)}
			\mathbf 1_N(\gamma(s))\,d\pi(\gamma)\,ds\\
			&=\int_a^b(e_s)_\#\pi(N)\,ds=0.
		\end{aligned}
		\]
		Thus, for $\pi$-almost every absolutely continuous curve
		$\gamma\in\Gamma$, we have
		\[
		\gamma(s)\in M^\ast
		\qquad\text{for almost every }s\in(a,b).
		\]
		
		Fix such a $\gamma$ and let $m\in L^1(a,b)$ be a
		nonnegative function satisfying
		\eqref{eq:manifold-curve-ac-estimate}.
		Choose $R\in\mathbb N$ such that
		$\sigma_\gamma([0,1])\subset B(0,R)$.
		By \eqref{eq:local-diffusion-distance-comparison} with
		$A=g_\alpha^{-1}$ and \eqref{eq:coordinate-curve-global-ac},
		we have, for all $0\le u<v\le1$,
		\[
		\begin{aligned}
			|\sigma_\gamma(v)-\sigma_\gamma(u)|
			&\le \frac{d_{g_\alpha}(\sigma_\gamma(v),\sigma_\gamma(u))}
			{\sqrt{\lambda_{\alpha,3R}}}\\
			&\le \frac{1}{\sqrt{\lambda_{\alpha,3R}}}
			\int_u^v(b-a)m(a+(b-a)r)\,dr.
		\end{aligned}
		\]
		Hence $\sigma_\gamma\in\operatorname{AC}([0,1];\R^n)$
		and thus $\sigma_\gamma$ is differentiable for almost every
		$t\in(0,1)$.
		
		Since $\gamma(s)\in M^\ast$ for almost every $s\in(a,b)$
		and
		$
		\sigma_\gamma(t)=\phi_\alpha(\gamma(a+(b-a)t)),
		$
		it follows that
		\[
		\dot\sigma_\gamma(t)
		=(b-a)(\dot\gamma(a+(b-a)t))_\alpha
		\qquad\text{for almost every }t\in(0,1).
		\]
		
		Finally, applying \textup{(ii)} to $\widetilde\pi$ and using
		the definition of $\widetilde\pi$ together with
		\eqref{eq:reparametrized-metric-speed-identity}, we obtain,
		for $\pi$-almost every absolutely continuous curve $\gamma\in\Gamma$,
		\[
		\begin{aligned}
			(b-a)|\dot\gamma|_{d_g}(s)
			=|\dot\sigma_\gamma|_{d_{g_\alpha}}(t)
			=\bigl|\sqrt{g_\alpha(\sigma_\gamma(t))}
			\,\dot\sigma_\gamma(t)\bigr|
			=(b-a)|\dot\gamma(s)|_{g(\gamma(s))}
		\end{aligned}
		\]
		for almost every $t\in(0,1)$, where $s=a+(b-a)t$.
		Dividing by $b-a$ and returning to the parameter $s$,
		we obtain
		\[
		|\dot\gamma|_{d_g}(s)
		=|\dot\gamma(s)|_{g(\gamma(s))}
		\qquad\text{for almost every }s\in(a,b).
		\]
		This proves \eqref{eq:manifold-curve-speed-on-interval}
		and hence the claim.
	\end{proof}
	
	\begin{proof}[Proof of Theorem~\ref{thm:curve-speeds}]
		By \cite[Theorem~1.1]{Radmacher}, it suffices to prove
		the equivalence of \textup{(iii)} and \textup{(iv)}.
		By \cite[Lemma~6.10]{Radmacher} and
		Lemma~\ref{lem:test-plan-speed-localization}, respectively,
		each of these conditions holds if and only if its
		coordinate formulation holds in every chart.
		
		For each $\alpha\in\Lambda$, the matrix field
		$A_\alpha=g_\alpha^{-1}$ is a local diffusion on $\R^n$ with
		\[
		d_{A_\alpha}=d_{g_\alpha}
		\qquad\text{and}\qquad
		\mu_{A_\alpha}=\mu_{g_\alpha}.
		\]
		The desired equivalence follows by applying
		Lemma~\ref{lem:local-diffusion-test-plan-speed}
		to each $A_\alpha$.
	\end{proof}
	
	In particular, the sufficient conditions in the final assertion
	of \cite[Theorem~1.1]{Radmacher} also yield an affirmative answer
	to Ryborz's question.
	
	\section{Proof of Theorem~\ref{thm:sobolev-equivalence}}
	\label{sec:proof-sobolev-equivalence}
	
	Let $A$ be a local diffusion on $\R^n$, with $d_A$ and
	$\mu_{g_A}$ as in Section~\ref{subsec:weak-differentials}.
	We compute the approximate upper limits defining
	$\operatorname{ap.Lip}_{d_g}$ and $\operatorname{ap.Lip}_{d_A}$
	with respect to $\mu_g$ and $\mu_{g_A}$, respectively.
	
	For a Borel function $f:\R^n\to\R$, fix $x\in\R^n$ and,
	for each $t\ge0$, set
	\[
	E_t:=\left\{y\in\R^n\setminus\{x\}:
	\frac{|f(y)-f(x)|}{d_A(x,y)}>t\right\}.
	\]
	By \eqref{eq:euclidean-approximate-upper-limit}, we have
	\[
	\operatorname{ap.Lip}_{d_A}f(x)
	=
	\inf\left\{t\ge0:
	\lim_{r\downarrow0}
	\frac{\mu_{g_A}\bigl(E_t\cap B_{d_A}(x,r)\bigr)}
	{\mu_{g_A}\bigl(B_{d_A}(x,r)\bigr)}
	=0\right\}.
	\]
	
	\begin{lem}\label{lem:local-diffusion-zero-density}
		Let $A$ be a local diffusion on $\mathbb R^n$. Then, for every
		$x\in\mathbb R^n$ and every Borel set $E\subset\mathbb R^n$,
		\begin{equation}\label{eq:local-diffusion-zero-density}
			\lim_{r\downarrow0}
			\frac{\mu_{g_A}(E\cap B_{d_A}(x,r))}
			{\mu_{g_A}(B_{d_A}(x,r))}=0
			\quad\Longleftrightarrow\quad
			\lim_{r\downarrow0}
			\frac{\mathcal L^n(E\cap B(x,r))}
			{\mathcal L^n(B(x,r))}=0.
		\end{equation}
		In particular, for every Borel function $f:\mathbb R^n\to\mathbb R$
		and every $x\in\mathbb R^n$, with $E_t$ as defined above, we have
		\begin{equation}\label{eq:diffusion-approximate-slope-euclidean-density}
			\operatorname{ap.Lip}_{d_A}f(x)
			=
			\inf\left\{t\ge0:
			\lim_{r\downarrow0}
			\frac{\mathcal L^n\bigl(E_t\cap B(x,r)\bigr)}
			{\mathcal L^n\bigl(B(x,r)\bigr)}
			=0\right\},
		\end{equation}
		where $B(x,r)$ denotes the Euclidean ball.
	\end{lem}
	
	\begin{proof}
		Fix $x\in\mathbb R^n$ and a Borel set $E\subset\mathbb R^n$.
		By \eqref{eq:local-diffusion-distance-comparison}, there exist
		$0<a\le b<\infty$ such that, for all sufficiently small $r>0$,
		\[
		B(x,ar)\subset B_{d_A}(x,r)\subset B(x,br).
		\]
		By \eqref{eq:diffusion-local-ellipticity}, the density $\sqrt{\det A^{-1}}$ of
		$\mu_{g_A}$ satisfies
		\[
		0<c\le\sqrt{\det A^{-1}}\le C<\infty
		\]
		almost everywhere in a neighborhood of $x$. Writing
		\[
		D_E(s):=\frac{\mathcal L^n(E\cap B(x,s))}
		{\mathcal L^n(B(x,s))},
		\]
		we obtain, for all sufficiently small $r>0$,
		\[
		\frac{c}{C}\left(\frac{a}{b}\right)^n D_E(ar)
		\le
		\frac{\mu_{g_A}(E\cap B_{d_A}(x,r))}
		{\mu_{g_A}(B_{d_A}(x,r))}
		\le
		\frac{C}{c}\left(\frac{b}{a}\right)^n D_E(br).
		\]
		The upper bound gives the implication from right to left in
		\eqref{eq:local-diffusion-zero-density}. The lower bound,
		with $r=s/a$, gives the converse.
		
		To prove the last assertion, apply \eqref{eq:local-diffusion-zero-density}
		to the Borel set $E_t$ for each $t\ge0$. This gives
		\[
		\lim_{r\downarrow0}
		\frac{\mu_{g_A}(E_t\cap B_{d_A}(x,r))}
		{\mu_{g_A}(B_{d_A}(x,r))}=0
		\quad\Longleftrightarrow\quad
		\lim_{r\downarrow0}
		\frac{\mathcal L^n(E_t\cap B(x,r))}
		{\mathcal L^n(B(x,r))}=0.
		\]
		Taking the infimum over all such $t\ge0$ gives the desired formula.
	\end{proof}
	
	\begin{lem}\label{lem:diffusion-approximate-slope}
		Let $A$ be a local diffusion on $\mathbb R^n$ satisfying
		the Rademacher property \eqref{rad}.
		Then, for every $f\in W^{1,1}_{\mathrm{loc}}(\mathbb R^n)$,
		\begin{equation}\label{eq:diffusion-approximate-slope-identity}
			\operatorname{ap.Lip}_{d_A}f(x)
			=\bigl|\sqrt{A(x)}Df(x)\bigr|
			\qquad\text{for almost all }x\in\mathbb R^n.
		\end{equation}
	\end{lem}
	\begin{proof}
		Fix  $f\in W^{1,1}_{\mathrm{loc}}(\mathbb R^n)$.
		By \cite[Theorem~1.3\textup{(iii)} and Corollary~4.12]{Radmacher},
		for almost every $x\in\mathbb R^n$, we have
		\begin{equation}\label{eq:approximate-slope-distance-expansion}
			d_A(x,x+h)=\bigl|\sqrt{A(x)^{-1}}h\bigr|+o(|h|)
			\qquad\text{as }h\to0.
		\end{equation}
		Moreover, by
		\cite[\S6.1.3, Theorem~4 and Remark~\textup{(ii)}]{EvansGariepy1992},
		for almost every $x\in\mathbb R^n$ we have
		\begin{equation}\label{eq:sobolev-approximate-differentiability}
			\operatorname*{ap\,lim}_{\substack{h\to0\\ h\ne0}}
			\frac{|f(x+h)-f(x)-Df(x)\cdot h|}{|h|}=0,
		\end{equation}
		where $Df$ denotes the weak gradient of $f$.
		Fix $x\in\mathbb R^n$ such that $A(x)$ is positive definite and
		both \eqref{eq:approximate-slope-distance-expansion} and
		\eqref{eq:sobolev-approximate-differentiability} hold.
		By \eqref{eq:sobolev-approximate-differentiability}, there exists
		a measurable set $E_x\subset\mathbb R^n$ such that
		\begin{equation}\label{eq:approximate-differentiability-density-one}
			\lim_{r\downarrow0}
			\frac{\mathcal L^n(E_x\cap B(0,r))}
			{\mathcal L^n(B(0,r))}=1
		\end{equation}
		and
		\begin{equation}\label{eq:sobolev-first-order-expansion}
			f(x+h)-f(x)=Df(x)\cdot h+o(|h|)
			\qquad\text{as }h\to0,\quad h\in E_x\setminus\{0\}.
		\end{equation}
		For $h\ne0$, set
		\[
		R_x(h):=\frac{|f(x+h)-f(x)|}{d_A(x,x+h)},
		\qquad
		Q_x(h):=\frac{|Df(x)\cdot h|}{|A(x)^{-1/2}h|}.
		\]
		Since $A(x)$ is positive definite, $\bigl|\sqrt{A(x)^{-1}}h\bigr|$
		is comparable to $|h|$. By
		\eqref{eq:local-diffusion-distance-comparison}, so is $d_A(x,x+h)$
		for all sufficiently small $|h|$.
		Using \eqref{eq:approximate-slope-distance-expansion} and
		\eqref{eq:sobolev-first-order-expansion}, we obtain
		\[
		R_x(h)=Q_x(h)+o(1)
		\qquad\text{as }h\to0,\quad h\in E_x\setminus\{0\}.
		\]
		By Lemma~\ref{lem:local-diffusion-zero-density}, we use
		\eqref{eq:diffusion-approximate-slope-euclidean-density} to compute
		$\operatorname{ap.Lip}_{d_A}f(x)$. By \eqref{eq:approximate-differentiability-density-one} and
		the preceding estimate, we obtain
		\[
		\operatorname{ap.Lip}_{d_A}f(x)
		=\operatorname*{ap\,limsup}_{h\to0}R_x(h)
		=\operatorname*{ap\,limsup}_{h\to0}Q_x(h).
		\]
		
		We claim that
		\[
		\operatorname*{ap\,limsup}_{h\to0}Q_x(h)
		=\max_{|\omega|=1}Q_x(\omega).
		\]
		Assuming the claim for the moment, we obtain
		\[
		\begin{aligned}
			\operatorname{ap.Lip}_{d_A}f(x)
			&=\max_{|\omega|=1}
			\frac{|Df(x)\cdot\omega|}{|A(x)^{-1/2}\omega|}\\
			&=\max_{|v|=1}|(A(x)^{1/2}Df(x))\cdot v|
			=|A(x)^{1/2}Df(x)|,
		\end{aligned}
		\]
		where we set $\omega=A(x)^{1/2}v/|A(x)^{1/2}v|$.
		This gives \eqref{eq:diffusion-approximate-slope-identity}.
		
		It remains to prove the claim.
		Since $Q_x(h)=Q_x(h/|h|)$ for every $h\ne0$, we have
		\[
		\operatorname*{ap\,limsup}_{h\to0}Q_x(h)
		\le\max_{|\omega|=1}Q_x(\omega).
		\]
		For the reverse inequality, fix $c<\max_{|\omega|=1}Q_x(\omega)$
		and set $C:=\{h\ne0:Q_x(h)>c\}$.
		By continuity and homogeneity of $Q_x$, $C$ is a nonempty open cone.
		Thus
		\[
		\frac{\mathcal L^n(C\cap B(0,r))}{\mathcal L^n(B(0,r))}
		=
		\frac{\mathcal L^n(C\cap B(0,1))}{\mathcal L^n(B(0,1))}
		>0
		\qquad\text{for every }r>0.
		\]
		It follows that $\operatorname*{ap\,limsup}_{h\to0}Q_x(h)\ge c$.
		Letting $c$ increase to $\max_{|\omega|=1}Q_x(\omega)$ proves the claim.
	\end{proof}
	
	\begin{lem}\label{lem:chart-approximate-slope-localization}
		For every Borel function $f:M\to\mathbb R$ and every
		$\alpha\in\Lambda$, we have
		\[
		\operatorname{ap.Lip}_{d_g}f\bigl(\phi_\alpha^{-1}(x)\bigr)
		=
		\operatorname{ap.Lip}_{d_{g_\alpha}}f_\alpha(x)
		\qquad\text{for every }x\in\mathbb R^n.
		\]
	\end{lem}
	\begin{proof}
		Fix $\alpha\in\Lambda$ and $x\in\mathbb R^n$, and set
		$p=\phi_\alpha^{-1}(x)$. Write
		$B_r:=B_{d_g}(p,r)$ and $\widetilde B_r:=B_{d_{g_\alpha}}(x,r)$.
		By \eqref{eq:euclidean-approximate-upper-limit}, it suffices to prove that,
		for every $a\ge0$ and all sufficiently small $r>0$,
		\begin{equation}\label{eq:chart-superlevel-density-identity}
			\frac{\mu_g\bigl(\{q\in B_r:|f(q)-f(p)|>a\,d_g(p,q)\}\bigr)}
			{\mu_g(B_r)}
			=
			\frac{\mu_{g_\alpha}\bigl(\{y\in\widetilde B_r:
				|f_\alpha(y)-f_\alpha(x)|>a\,d_{g_\alpha}(x,y)\}\bigr)}
			{\mu_{g_\alpha}(\widetilde B_r)}.
		\end{equation}
		
		Fix $a\ge0$ and $0<r<r_{\alpha,p}$, where $r_{\alpha,p}$
		is given by \cite[Lemma~6.4]{Radmacher}.
		By this lemma, $B_r\subset U_\alpha$ and
		\begin{equation}\label{eq:chart-distance-from-basepoint}
			d_g(p,q)=d_{g_\alpha}(x,\phi_\alpha(q))
			\qquad\text{for every }q\in B_r.
		\end{equation}
		Thus $\phi_\alpha(B_r)\subset\widetilde B_r$.
		For the reverse inclusion, let $y\in\widetilde B_r$.
		By \eqref{eq:manifold-intrinsic-distance}, \eqref{eq:coordinate-intrinsic-distance} and \eqref{eq:weak-differential-coordinate-norm},
		\[
		d_g(p,\phi_\alpha^{-1}(y))\le d_{g_\alpha}(x,y)<r,
		\]
		so $\phi_\alpha^{-1}(y)\in B_r$.
		Hence $\phi_\alpha(B_r)=\widetilde B_r$.
		
		For $q\in B_r$, set $y=\phi_\alpha(q)$.
		Since $f_\alpha(y)=f(q)$ and $f_\alpha(x)=f(p)$,
		\eqref{eq:chart-distance-from-basepoint} gives
		\[
		|f(q)-f(p)|>a\,d_g(p,q)
		\quad\Longleftrightarrow\quad
		|f_\alpha(y)-f_\alpha(x)|>a\,d_{g_\alpha}(x,y).
		\]
		Since $\phi_\alpha(B_r)=\widetilde B_r$, it follows that
		\[
		\phi_\alpha\bigl(\{q\in B_r:|f(q)-f(p)|>a\,d_g(p,q)\}\bigr)
		=
		\{y\in\widetilde B_r:
		|f_\alpha(y)-f_\alpha(x)|>a\,d_{g_\alpha}(x,y)\}.
		\]
		By \eqref{riem-vol}, $\phi_\alpha$ preserves the measures of both
		the ball and the superlevel set, proving
		\eqref{eq:chart-superlevel-density-identity}.
	\end{proof}

	\begin{lem}\label{lem:weak-upper-gradient-coordinate-characterization}
		Let $1<p<\infty$ and let $(M,d_g,g)$ be a complete
		quasi-Riemannian manifold.
		Let $f:M\to\mathbb R$ and $G:M\to[0,\infty]$ be Borel functions
		with $f,G\in L^p(M,\mu_g)$. The following are equivalent.
		\begin{enumerate}
			\item[\textup{(i)}]
			$G$ is a $p$-weak upper gradient of $f$ on $(M,d_g,\mu_g)$.
			
			\item[\textup{(ii)}]
			For every $\alpha\in\Lambda$, we have
			$f_\alpha\in W^{1,p}_{\mathrm{loc}}(\mathbb R^n)$ and
			\[
			\bigl|g_\alpha(x)^{-1/2}Df_\alpha(x)\bigr|
			\le G\bigl(\phi_\alpha^{-1}(x)\bigr)
			\qquad\text{for almost all }x\in\mathbb R^n.
			\]
		\end{enumerate}
		In particular, for every $f\in W^{1,p}_{\mathrm{co}}(M,g,\mu_g)$,
		\begin{equation}\label{eq:minimal-weak-upper-gradient-riemannian}
			|Df|_{\mathrm{w},p}=|\nabla_g f|_g
			\qquad\text{almost everywhere on }M.
		\end{equation}
	\end{lem}
	\begin{proof}
		Assume \textup{(i)}. To prove \textup{(ii)}, fix $\alpha\in\Lambda$
		and $B=B(0,R)$. It suffices to show that $f_\alpha\in W^{1,p}(B)$
		and that
		\begin{equation}\label{eq:coordinate-gradient-upper-bound}
			\bigl|g_\alpha^{-1/2}Df_\alpha\bigr|
			\le G\circ\phi_\alpha^{-1}
			\qquad\text{almost everywhere on }B.
		\end{equation}
		Since $G\in L^p(M,\mu_g)$ is a $p$-weak upper gradient of $f$,
		we have $|Df|_{\mathrm{w},p}\le G$ $\mu_g$-almost everywhere.
		By \cite[Proposition~4.3, Theorem~7.4 and \S8.2]{AGS2013},
		there exist Lipschitz functions $f_k$ on $(M,d_g)$ such that
		\begin{equation}\label{eq:lipschitz-approximation-weak-upper-gradient}
			f_k\to f
			\qquad\text{and}\qquad
			\operatorname{Lip}_{d_g}f_k\to |Df|_{\mathrm{w},p}
			\qquad\text{in }L^p(M,\mu_g).
		\end{equation}
		Write $(f_k)_\alpha=f_k\circ\phi_\alpha^{-1}$. By
		Section~\ref{subsec:weak-differentials}, $(f_k)_\alpha$ is locally Lipschitz.
		By the Rademacher property and
		\eqref{eq:weak-differential-coordinate-norm},
		\begin{equation}\label{eq:lipschitz-approximation-coordinate-slope}
			\bigl|g_\alpha^{-1/2}D\bigl((f_k)_\alpha\bigr)\bigr|
			=(\operatorname{Lip}_{d_g}f_k)\circ\phi_\alpha^{-1}
			\qquad\text{for $\mathcal L^n$-almost every }x\in B.
		\end{equation}
		Combining \eqref{ellip} and \eqref{riem-vol} with
		\eqref{eq:lipschitz-approximation-weak-upper-gradient} and
		\eqref{eq:lipschitz-approximation-coordinate-slope}, we obtain
		\[
		\begin{aligned}
			\|(f_k)_\alpha-f_\alpha\|_{L^p(B)}
			&\le C\|f_k-f\|_{L^p(M,\mu_g)}\longrightarrow0,\\
			\sup_k\bigl\|D\bigl((f_k)_\alpha\bigr)\bigr\|_{L^p(B;\mathbb R^n)}
			&\le C\sup_k\|\operatorname{Lip}_{d_g}f_k\|_{L^p(M,\mu_g)}
			<\infty,
		\end{aligned}
		\]
		where $C$ is independent of $k$. Hence $f_\alpha\in W^{1,p}(B)$ and,
		after passing to a subsequence,
		$D\bigl((f_k)_\alpha\bigr)\rightharpoonup Df_\alpha$ in $L^p(B;\mathbb R^n)$.
		Since $g_\alpha^{-1/2}$ is essentially bounded on $B$, we apply
		the weak lower semicontinuity of the $L^p$ norm to obtain,
		for every measurable $E\subset B$,
		\[
		\begin{aligned}
			\int_E \bigl|g_\alpha^{-1/2}Df_\alpha\bigr|^p\,dx
			&\le \liminf_{k\to\infty}
			\int_E \bigl|g_\alpha^{-1/2}D\bigl((f_k)_\alpha\bigr)\bigr|^p\,dx\\
			&= \int_E \bigl(|Df|_{\mathrm{w},p}
			\circ\phi_\alpha^{-1}\bigr)^p\,dx
			\le \int_E \bigl(G\circ\phi_\alpha^{-1}\bigr)^p\,dx.
		\end{aligned}
		\]
		For the equality, we use
		\eqref{eq:lipschitz-approximation-coordinate-slope} and
		the strong convergence
		\[
		(\operatorname{Lip}_{d_g}f_k)\circ\phi_\alpha^{-1}
		\to |Df|_{\mathrm{w},p}\circ\phi_\alpha^{-1}
		\qquad\text{in }L^p(B),
		\]
		which follows from
		\eqref{eq:lipschitz-approximation-weak-upper-gradient},
		\eqref{ellip} and \eqref{riem-vol}. Since $E\subset B$ is arbitrary,
		we obtain \eqref{eq:coordinate-gradient-upper-bound}.
		
		Conversely, assume \textup{(ii)}. To prove \textup{(i)}, fix a
		$q$-test plan $\pi$ on $(M,d_g,\mu_g)$, where $q=p/(p-1)$.
		By Remark~\ref{rem:p-weak-upper-gradient-curvewise}, it suffices
		to prove \eqref{eq:p-weak-upper-gradient-curvewise} for
		$\pi$-almost every curve.
		
		Fix $\alpha\in\Lambda$ and $m\in\mathbb N$, and set
		$B=B(0,m)$ and $U=\phi_\alpha^{-1}(B)$.
		For each $a,b\in\mathbb Q\cap[0,1]$ with $a<b$, let
		$\Gamma=\{\gamma\in C([0,1];M):\gamma([a,b])\subset U\}$.
		We claim that, for $\pi$-almost every $\gamma\in\Gamma$,
		\begin{equation}\label{eq:coordinate-ball-upper-gradient}
			|f(\gamma(b))-f(\gamma(a))|
			\le \int_a^b G(\gamma(t))\,|\dot\gamma|_{d_g}(t)\,dt.
		\end{equation}
		Assume the claim. For each $\alpha\in\Lambda$, $m\in\mathbb N$,
		and $a,b\in\mathbb Q\cap[0,1]$ with $a<b$, let $E_{\alpha,m,a,b}$
		be the $\pi$-null set of exceptional curves in the claim. Set
		\[
		E:=\bigcup_{\alpha\in\Lambda}\bigcup_{m\in\mathbb N}
		\bigcup_{\substack{a,b\in\mathbb Q\cap[0,1]\\a<b}}
		E_{\alpha,m,a,b}.
		\]
		Since this union is countable, $\pi(E)=0$.
		
		Fix an absolutely continuous curve $\gamma\notin E$.
		We may choose $N\in\mathbb N$ such that, setting
		$t_j=j/N$ for $j=0,\ldots,N$, we have
		\[
		\forall j=1,\ldots,N,\quad
		\exists\,(\alpha_j,m_j)\in\Lambda\times\mathbb N
		\quad\text{such that}\quad
		\gamma([t_{j-1},t_j])
		\subset\phi_{\alpha_j}^{-1}(B(0,m_j)).
		\]
		Indeed, we apply the Lebesgue number lemma to the open cover
		\[
		\bigl\{
		\gamma^{-1}(\phi_\alpha^{-1}(B(0,m))):
		\alpha\in\Lambda,\ m\in\mathbb N
		\bigr\}
		\]
		of $[0,1]$ and choose $N$ such that $1/N$ is smaller than
		a Lebesgue number of this cover.
		Since the $t_j$ are rational, we  apply
		\eqref{eq:coordinate-ball-upper-gradient} on each subinterval to obtain
		\[
		|f(\gamma(1))-f(\gamma(0))|
		\le \sum_{j=1}^N |f(\gamma(t_j))-f(\gamma(t_{j-1}))|
		\le \int_0^1 G(\gamma(t))\,|\dot\gamma|_{d_g}(t)\,dt.
		\]
		Thus \eqref{eq:p-weak-upper-gradient-curvewise} holds for
		$\pi$-almost every $\gamma$.
		
		We now prove the claim in three steps.
		
		\smallskip
		\noindent
		\textbf{Step 1.} We first construct Lipschitz functions $u_k$
		on $(M,d_g)$ such that $u_k\to f$ and
		$\operatorname{Lip}_{d_g}u_k\to|\nabla_g f|_g$
		in $L^p(U,\mu_g)$.
		
		Choose $(u_k)_\alpha\in C_c^\infty(\mathbb R^n)$ such that
		$(u_k)_\alpha\to f_\alpha$ in $W^{1,p}(B)$. Define $u_k$ on $M$ by
		\[
		u_k(p):=
		\begin{cases}
			(u_k)_\alpha(\phi_\alpha(p)), & p\in U_\alpha,\\
			0, & p\in M\setminus U_\alpha.
		\end{cases}
		\]
		We have $u_k\in\operatorname{Lip}_{\mathrm{loc}}(M)$.
		Indeed, for any $\beta\in\Lambda$ with $U_\beta\cap U_\alpha\ne\emptyset$,
		the function
		\[
		(u_k)_\beta=u_k\circ\phi_\beta^{-1}
		=(u_k)_\alpha\circ(\phi_\alpha\circ\phi_\beta^{-1})
		\qquad\text{on }\phi_\beta(U_\alpha\cap U_\beta)
		\]
		is locally Lipschitz there. Since $u_k$ has compact support in
		$U_\alpha$, $(u_k)_\beta$ vanishes on an open neighbourhood of
		every point outside $\phi_\beta(U_\alpha\cap U_\beta)$. Hence
		$(u_k)_\beta$ is locally Lipschitz on $\R^n$.
		
		By Section~\ref{subsec:weak-differentials},
		$u_k\in\operatorname{Lip}_{\mathrm{loc}}(M,d_g)$ and hence
		$u_k\in\operatorname{Lip}(M,d_g)$ by compactness of $\operatorname{supp}u_k$.
		By the Rademacher property and
		\eqref{eq:weak-differential-coordinate-norm}, we have
		\begin{equation}\label{eq:coordinate-slope-and-gradient}
			(\operatorname{Lip}_{d_g}u_k)\circ\phi_\alpha^{-1}
			=\bigl|g_\alpha^{-1/2}D\bigl((u_k)_\alpha\bigr)\bigr|,
			\qquad
			|\nabla_g f|_g\circ\phi_\alpha^{-1}
			=\bigl|g_\alpha^{-1/2}Df_\alpha\bigr|
		\end{equation}
		almost everywhere on $B$.
		By \eqref{ellip} and \eqref{riem-vol},
		\[
		\begin{aligned}
			\int_U |u_k-f|^p\,d\mu_g
			&= \int_B |(u_k)_\alpha-f_\alpha|^p
			\sqrt{\det g_\alpha}\,dx \\
			&\le C\int_B |(u_k)_\alpha-f_\alpha|^p\,dx
			\longrightarrow 0.
		\end{aligned}
		\]
		Using \eqref{eq:coordinate-slope-and-gradient} and the triangle
		inequality, we obtain
		\[
		\begin{aligned}
			\int_U \bigl|\operatorname{Lip}_{d_g}u_k-|\nabla_g f|_g\bigr|^p
			\,d\mu_g
			&= \int_B
			\Bigl|\,\bigl|g_\alpha^{-1/2}D\bigl((u_k)_\alpha\bigr)\bigr|
			-\bigl|g_\alpha^{-1/2}Df_\alpha\bigr|\,\Bigr|^p
			\sqrt{\det g_\alpha}\,dx \\
			&\le C\int_B \bigl|D\bigl((u_k)_\alpha\bigr)-Df_\alpha\bigr|^p\,dx
			\longrightarrow 0,
		\end{aligned}
		\]
		since $(u_k)_\alpha\to f_\alpha$ in $W^{1,p}(B)$.
		
		\smallskip
		\noindent
		\textbf{Step 2.} Fix $a,b\in\mathbb Q\cap[0,1]$ with $a<b$ and set
		$\Gamma=\{\gamma:\gamma([a,b])\subset U\}$. We show that, for each
		$k$ and $\pi$-almost every $\gamma\in\Gamma$,
		\[
		|u_k(\gamma(b))-u_k(\gamma(a))|
		\le \int_a^b \operatorname{Lip}_{d_g}u_k(\gamma(t))\,
		|\dot\gamma|_{d_g}(t)\,dt.
		\]
		Since $\pi\bigl(\operatorname{AC}([0,1];(M,d_g))\bigr)=1$,
		it suffices to consider
		$\gamma\in\Gamma\cap\operatorname{AC}([0,1];(M,d_g))$. Fix such a $\gamma$. Since $u_k\in\lip(M,d_g)$, we have
		$(u_k\circ\gamma)|_{[a,b]}\in\operatorname{AC}([a,b];\mathbb R)$.
		
		For almost every $t\in(a,b)$, both $(u_k\circ\gamma)'(t)$ and
		$|\dot\gamma|_{d_g}(t)$ exist. Fix such a $t$ and let $\varepsilon>0$.
		By the continuity of $\gamma$ and the definition of the
		pointwise slope, we have
		\[
		|u_k(\gamma(s))-u_k(\gamma(t))|
		\le \bigl(\operatorname{Lip}_{d_g}u_k(\gamma(t))+\varepsilon\bigr)
		d_g(\gamma(s),\gamma(t))
		\]
		for all $s$ sufficiently close to $t$.
		Dividing by $|s-t|$ for $s\ne t$ and letting first $s\to t$ and then
		$\varepsilon\downarrow0$, we obtain
		\begin{equation}\label{eq:lipschitz-curve-derivative-bound}
			\bigl|(u_k\circ\gamma)'(t)\bigr|
			\le \operatorname{Lip}_{d_g}u_k(\gamma(t))\,|\dot\gamma|_{d_g}(t).
		\end{equation}
		Applying the fundamental theorem of calculus and
		\eqref{eq:lipschitz-curve-derivative-bound}, we obtain
		\begin{equation}\label{eq:lipschitz-curve-endpoint-estimate}
			|u_k(\gamma(b))-u_k(\gamma(a))|
			\le \int_a^b \bigl|(u_k\circ\gamma)'(t)\bigr|\,dt
			\le \int_a^b \operatorname{Lip}_{d_g}u_k(\gamma(t))\,
			|\dot\gamma|_{d_g}(t)\,dt.
		\end{equation}
		
		\smallskip
		\noindent
		\textbf{Step 3.}
		Fix $t\in\{a,b\}$. Since $\Gamma\subset e_t^{-1}(U)$, we use
		the bounded compression of $\pi$ to obtain
		\[
		\begin{aligned}
			\int_\Gamma |u_k(\gamma(t))-f(\gamma(t))|^p\,d\pi(\gamma)
			&\le \int_U |u_k-f|^p\,d\bigl((e_t)_\#\pi\bigr)\\
			&\le C_\pi\int_U |u_k-f|^p\,d\mu_g
			\longrightarrow 0.
		\end{aligned}
		\]
		Since $\pi(\Gamma)\le1$, we apply H\"older's inequality to obtain
		\begin{equation}\label{eq:curve-endpoint-l1-convergence}
			u_k(\gamma(a))\to f(\gamma(a))
			\qquad\text{and}\qquad
			u_k(\gamma(b))\to f(\gamma(b))
			\qquad\text{in }L^1(\Gamma,\pi).
		\end{equation}
		Set
		$F_k=\bigl|\operatorname{Lip}_{d_g}u_k-|\nabla_g f|_g\bigr|$ on $U$.
		For every $t\in[a,b]$, bounded compression gives
		\[
		\int_\Gamma F_k(\gamma(t))^p\,d\pi(\gamma)
		\le \int_U F_k^p\,d\bigl((e_t)_\#\pi\bigr)
		\le C_\pi\|F_k\|_{L^p(U,\mu_g)}^p.
		\]
		Hence, by H\"older's inequality,
		\begin{equation}\label{eq:curve-integral-l1-convergence}
			\begin{aligned}
				&\int_\Gamma\!\int_a^b
				F_k(\gamma(t))\,|\dot\gamma|_{d_g}(t)\,dt\,d\pi(\gamma)\\
				&\quad\le
				\left(\int_a^b\!\int_\Gamma
				F_k(\gamma(t))^p\,d\pi(\gamma)\,dt\right)^{1/p}
				\left(\int_\Gamma\!\int_a^b
				|\dot\gamma|_{d_g}^{\,q}(t)\,dt\,d\pi(\gamma)\right)^{1/q}\\
				&\quad\le
				\bigl((b-a)C_\pi\bigr)^{1/p}\|F_k\|_{L^p(U,\mu_g)}
				\left(\int_\Gamma\!\int_a^b
				|\dot\gamma|_{d_g}^{\,q}(t)\,dt\,d\pi(\gamma)\right)^{1/q}
				\longrightarrow 0,
			\end{aligned}
		\end{equation}
		since $F_k\to0$ in $L^p(U,\mu_g)$ and $\pi$ is a $q$-test plan.
		
		By the triangle inequality and \eqref{eq:curve-integral-l1-convergence},
		we obtain
		\begin{equation}\label{eq:curve-slope-integral-limit}
			\int_a^b \operatorname{Lip}_{d_g}u_k(\gamma(t))\,|\dot\gamma|_{d_g}(t)\,dt
			\longrightarrow
			\int_a^b |\nabla_g f|_g(\gamma(t))\,|\dot\gamma|_{d_g}(t)\,dt
			\qquad\text{in }L^1(\Gamma,\pi).
		\end{equation}
		
		By \eqref{eq:curve-endpoint-l1-convergence} and
		\eqref{eq:curve-slope-integral-limit}, we may pass to the limit
		along a common subsequence in \eqref{eq:lipschitz-curve-endpoint-estimate}
		to obtain
		\[
		|f(\gamma(b))-f(\gamma(a))|
		\le \int_a^b |\nabla_g f|_g(\gamma(t))\,|\dot\gamma|_{d_g}(t)\,dt
		\]
		for $\pi$-almost every $\gamma\in\Gamma$.
		
		By \textup{(ii)} and \eqref{eq:coordinate-slope-and-gradient},
		\[
		N:=\{p\in U:|\nabla_g f|_g(p)>G(p)\},
		\qquad \mu_g(N)=0.
		\]
		By Fubini's theorem and bounded compression,
		\[
		\int_\Gamma\!\int_a^b \mathbf{1}_N(\gamma(t))\,dt\,d\pi(\gamma)
		\le \int_a^b (e_t)_\#\pi(N)\,dt
		\le (b-a)C_\pi\mu_g(N)=0.
		\]
		Thus, for $\pi$-almost every $\gamma\in\Gamma$,
		\[
		|\nabla_g f|_g(\gamma(t))\le G(\gamma(t))
		\qquad\text{for almost every }t\in[a,b],
		\]
		and hence
		\[
		|f(\gamma(b))-f(\gamma(a))|
		\le \int_a^b |\nabla_g f|_g(\gamma(t))\,|\dot\gamma|_{d_g}(t)\,dt
		\le \int_a^b G(\gamma(t))\,|\dot\gamma|_{d_g}(t)\,dt.
		\]
		This proves the claim and hence \textup{(i)}.
		
		Finally, let $f\in W^{1,p}_{\mathrm{co}}(M,g,\mu_g)$.
		To prove \eqref{eq:minimal-weak-upper-gradient-riemannian},
		it suffices to show that $|\nabla_g f|_g$ is a $p$-weak upper
		gradient of $f$ and that $|\nabla_g f|_g\le |Df|_{\mathrm{w},p}$
		almost everywhere. By \eqref{eq:weak-differential-coordinate-norm},
		\textup{(ii)} holds with $G=|\nabla_g f|_g\in L^p(M,\mu_g)$.
		The implication \textup{(ii)}$\Rightarrow$\textup{(i)} therefore
		gives the first assertion. By minimality,
		$|Df|_{\mathrm{w},p}\le|\nabla_g f|_g$ almost everywhere, so
		$|Df|_{\mathrm{w},p}\in L^p(M,\mu_g)$. Applying
		\textup{(i)}$\Rightarrow$\textup{(ii)} with
		$G=|Df|_{\mathrm{w},p}$ gives the reverse inequality in each
		chart and hence $\mu_g$-almost everywhere on $M$.
	\end{proof}
	
	To compare the Sobolev spaces defined by the Cheeger energy and by
	weak upper gradients, we recall the notion of a $p$-relaxed slope
	from \cite[Definition~4.2]{AGS2013}.
	
	\begin{defn}[$p$-relaxed slope]\label{def:p-relaxed-slope}
		\normalfont
		Let $1<p<\infty$ and let $f\in L^p(M,\mathcal H^n_{d_g})$.
		We call $s\in L^p(M,\mathcal H^n_{d_g})$ a \emph{$p$-relaxed slope}
		of $f$ if there exist $\widetilde s\in L^p(M,\mathcal H^n_{d_g})$
		and a sequence $(f_k)$ in
		$\operatorname{Lip}(M,d_g)\cap L^p(M,\mathcal H^n_{d_g})$ such that
		\[
		f_k\to f
		\qquad\text{and}\qquad
		\operatorname{Lip}_{d_g}f_k\rightharpoonup\widetilde s
		\qquad\text{in }L^p(M,\mathcal H^n_{d_g}),
		\]
		and $\widetilde s\le s$ $\mathcal H^n_{d_g}$-almost everywhere on $M$.
		We denote by $|Df|_{*,p}$ the \emph{minimal $p$-relaxed slope} of $f$,
		that is, the $p$-relaxed slope of $f$ with smallest
		$L^p(M,\mathcal H^n_{d_g})$ norm.
	\end{defn}
	
	If $f$ admits a $p$-relaxed slope, then its minimal $p$-relaxed slope
	exists and is unique \cite[p.~979, after Definition~4.2]{AGS2013}.
	
	\begin{proof}[Proof of $W^{1,p}_{\mathrm{Ch}}=W^{1,p}_{\mathrm{UG}}$
		in Theorem~\ref{thm:sobolev-equivalence}]
		Since $(M,d_g,g)$ is quasi-Riemannian, we have
		$\mathcal H^n_{d_g}=\mu_g$. It suffices to prove the following
		claim: a function $f\in L^p(M,\mu_g)$ has finite $p$-Cheeger
		energy if and only if it admits a $p$-relaxed slope, and in
		this case
		\[
		\operatorname{Ch}_p(f)
		=\frac1p\int_M |Df|_{*,p}^{\,p}\,d\mu_g.
		\]
		
		Assume for the moment that the claim holds.
		Since $(M,d_g)$ is complete and separable and $\mu_g$ is locally
		finite, we may apply \cite[Theorem~7.4 and \S8.2]{AGS2013}
		together with Remark~\ref{rem:p-weak-upper-gradient-curvewise}.
		Thus, for every $f\in L^p(M,\mu_g)$,
		\[
		f\in W^{1,p}_{\mathrm{UG}}(M,d_g,\mu_g)
		\quad\Longleftrightarrow\quad
		f\text{ admits a }p\text{-relaxed slope}.
		\]
		Combining this equivalence with the claim, we obtain
		\[
		W^{1,p}_{\mathrm{Ch}}(M,d_g,\mathcal H^n_{d_g})
		=W^{1,p}_{\mathrm{UG}}(M,d_g,\mu_g).
		\]
		Moreover, for every $f$ in this common space,
		\cite[Theorem~7.4 and \S8.2]{AGS2013} gives
		\[
		|Df|_{*,p}=|Df|_{\mathrm{w},p}
		\qquad\mu_g\text{-almost everywhere on }M.
		\]
		Hence, by the claim,
		\begin{equation}\label{eq:sobolev-equivalence-cheeger-energy}
			\operatorname{Ch}_p(f)
			=\frac1p\int_M |Df|_{*,p}^{\,p}\,d\mu_g
			=\frac1p\int_M |Df|_{\mathrm{w},p}^{\,p}\,d\mu_g.
		\end{equation}
		
		It remains to prove the claim. Suppose first that
		$\operatorname{Ch}_p(f)<\infty$. For each $k\in\mathbb N$,
		we  choose $f_k\in\operatorname{Lip}_b(M,d_g)\cap L^p(M,\mu_g)$
		such that
		\begin{equation}\label{eq:cheeger-energy-approximating-sequence}
			\|f_k-f\|_{L^p(M,\mu_g)}<\frac1k,
			\qquad
			\frac1p\int_M \bigl(\operatorname{Lip}_{d_g}f_k\bigr)^p\,d\mu_g
			<\operatorname{Ch}_p(f)+\frac1k.
		\end{equation}
		Indeed, in the definition of $\operatorname{Ch}_p(f)$, choose a
		sequence whose energy has liminf less than
		$\operatorname{Ch}_p(f)+1/k$, and then take a sufficiently late
		term satisfying both inequalities. Since $f_k\to f$ in $L^p(M,\mu_g)$,
		the definition of $\operatorname{Ch}_p(f)$ also gives
		\[
		\operatorname{Ch}_p(f)
		\le \liminf_{k\to\infty}\frac1p
		\int_M \bigl(\operatorname{Lip}_{d_g}f_k\bigr)^p\,d\mu_g
		\le \limsup_{k\to\infty}\frac1p
		\int_M \bigl(\operatorname{Lip}_{d_g}f_k\bigr)^p\,d\mu_g
		\le \operatorname{Ch}_p(f).
		\]
		
		By \eqref{eq:cheeger-energy-approximating-sequence},
		$(\operatorname{Lip}_{d_g}f_k)_k$ is bounded in $L^p(M,\mu_g)$.
		Since $1<p<\infty$, the reflexivity of $L^p(M,\mu_g)$ gives,
		after passing to a subsequence,
		$\operatorname{Lip}_{d_g}f_k\rightharpoonup s$ in $L^p(M,\mu_g)$
		for some $s\in L^p(M,\mu_g)$. By
		Definition~\ref{def:p-relaxed-slope}, $s$ is a $p$-relaxed slope
		of $f$. By the minimality of $|Df|_{*,p}$ and weak lower
		semicontinuity of the $L^p$ norm,
		\[
		\frac1p\int_M |Df|_{*,p}^{\,p}\,d\mu_g
		\le \frac1p\int_M s^p\,d\mu_g
		\le \liminf_{k\to\infty}\frac1p\int_M \bigl(\operatorname{Lip}_{d_g}f_k\bigr)^p\,d\mu_g
		= \operatorname{Ch}_p(f).
		\]
		
		Conversely, suppose that $f$ admits a $p$-relaxed slope.
		By \cite[Proposition~4.3]{AGS2013}, there exist
		$f_k\in\operatorname{Lip}(M,d_g)\cap L^p(M,\mu_g)$ such that
		\[
		f_k\to f
		\qquad\text{and}\qquad
		\operatorname{Lip}_{d_g}f_k\to |Df|_{*,p}
		\qquad\text{in }L^p(M,\mu_g).
		\]
		To obtain bounded approximants, choose $R_k>0$ so that
		$v_k:=\max\{-R_k,\min\{f_k,R_k\}\}$ satisfies
		$\|v_k-f_k\|_{L^p(M,\mu_g)}<1/k$. Then $v_k\to f$ in
		$L^p(M,\mu_g)$ and
		$\operatorname{Lip}_{d_g}v_k\le\operatorname{Lip}_{d_g}f_k$.
		Using $(v_k)$ in the definition of $\operatorname{Ch}_p$, we obtain
		\[
		\operatorname{Ch}_p(f)
		\le \liminf_{k\to\infty}\!\frac1p\int_M \bigl(\operatorname{Lip}_{d_g}v_k\bigr)^p\,d\mu_g
		\le \liminf_{k\to\infty}\!\frac1p\int_M \bigl(\operatorname{Lip}_{d_g}f_k\bigr)^p\,d\mu_g
		= \frac1p\int_M |Df|_{*,p}^{\,p}\,d\mu_g < \infty.
		\]
	\end{proof}
	
	\begin{proof}[Proof of $W^{1,p}_{\mathrm{UG}}=W^{1,p}_{\mathrm{co}}$
		in Theorem~\ref{thm:sobolev-equivalence}]
		Let $f\in W^{1,p}_{\mathrm{UG}}(M,d_g,\mu_g)$ and let
		$G\in L^p(M,\mu_g)$ be a $p$-weak upper gradient of $f$.
		By Lemma~\ref{lem:weak-upper-gradient-coordinate-characterization},
		for every $\alpha\in\Lambda$ we have
		$f_\alpha\in W^{1,p}_{\mathrm{loc}}(\mathbb R^n)$ and
		\[
		\bigl|g_\alpha(x)^{-1/2}Df_\alpha(x)\bigr|
		\le G\bigl(\phi_\alpha^{-1}(x)\bigr)
		\qquad\text{for almost all }x\in\mathbb R^n.
		\]
		The left-hand side is the coordinate expression for $|\nabla_g f|_g$.
		Since the atlas is countable, $|\nabla_g f|_g\le G$ holds
		$\mu_g$-almost everywhere on $M$. Thus
		$|\nabla_g f|_g\in L^p(M,\mu_g)$, and hence
		$f\in W^{1,p}_{\mathrm{co}}(M,g,\mu_g)$.
		
		Conversely, let $f\in W^{1,p}_{\mathrm{co}}(M,g,\mu_g)$ and set
		$G:=|\nabla_g f|_g\in L^p(M,\mu_g)$. For every $\alpha\in\Lambda$,
		we have $f_\alpha\in W^{1,p}_{\mathrm{loc}}(\mathbb R^n)$ and
		\[
		\bigl|g_\alpha(x)^{-1/2}Df_\alpha(x)\bigr|
		=G\bigl(\phi_\alpha^{-1}(x)\bigr)
		\qquad\text{for almost all }x\in\mathbb R^n.
		\]
		Thus $G$ satisfies the coordinate bound in
		Lemma~\ref{lem:weak-upper-gradient-coordinate-characterization}
		with equality. Thus $|\nabla_g f|_g$ is a $p$-weak upper gradient of $f$.
		Hence $f\in W^{1,p}_{\mathrm{UG}}(M,d_g,\mu_g)$.
	\end{proof}
	
	\begin{proof}[Proof of $W^{1,p}_{\mathrm{diff}}=W^{1,p}_{\mathrm{co}}$
		in Theorem~\ref{thm:sobolev-equivalence}]
		Let $f\in W^{1,p}_{\mathrm{diff}}(M,g,\mu_g)$.
		By \eqref{eq:chart-weak-differential}, each $f_\alpha$ belongs to
		$W^{1,1}_{\mathrm{loc}}(\mathbb R^n)$. By
		\eqref{eq:weak-differential-coordinate-norm}, we have
		\[
		|df|_{g^{-1}}\bigl(\phi_\alpha^{-1}(x)\bigr)
		=\bigl|g_\alpha(x)^{-1/2}Df_\alpha(x)\bigr|
		\qquad\text{for almost all }x\in\mathbb R^n.
		\]
		Fix any $\alpha\in\Lambda$. For every $R>0$, set $B_R=B(0,R)$.
		Since $f,|df|_{g^{-1}}\in L^p(M,\mu_g)$, it follows from
		\eqref{ellip}, \eqref{riem-vol}, and
		\eqref{eq:weak-differential-coordinate-norm} that
		\[
		\begin{aligned}
			\int_{B_R} |f_\alpha|^p\,dx
			&\le C \int_{\phi_\alpha^{-1}(B_R)} |f|^p\,d\mu_g < \infty, \\[3pt]
			\int_{B_R} |Df_\alpha|^p\,dx
			&\le \lambda_{\alpha,R}^{-p/2}
			\int_{B_R} \bigl|g_\alpha^{-1/2}Df_\alpha\bigr|^p\,dx
			\le C \int_{\phi_\alpha^{-1}(B_R)} |df|_{g^{-1}}^p\,d\mu_g < \infty,
		\end{aligned}
		\]
		where $C=C(\alpha,R,p)$. Since these estimates hold for every $R>0$,
		we conclude that $f_\alpha\in W^{1,p}_{\mathrm{loc}}(\mathbb R^n)$.
		Together with $|\nabla_g f|_g=|df|_{g^{-1}}$, this gives
		$f\in W^{1,p}_{\mathrm{co}}(M,g,\mu_g)$.
		
		Conversely, let $f\in W^{1,p}_{\mathrm{co}}(M,g,\mu_g)$. Then
		$f_\alpha\in W^{1,p}_{\mathrm{loc}}(\mathbb R^n)$ for every
		$\alpha\in\Lambda$. By the Sobolev chain rule, the weak gradients
		$Df_\alpha$ satisfy \eqref{eq:differential-coordinate-change} on
		chart overlaps and hence define a one-form on $M$. By
		\eqref{eq:chart-weak-differential}, this one-form is $df$.
		Since $|\nabla_g f|_g\in L^p(M,\mu_g)$,
		\eqref{eq:weak-differential-coordinate-norm} gives
		$|df|_{g^{-1}}\in L^p(M,\mu_g)$. Hence
		$f\in W^{1,p}_{\mathrm{diff}}(M,g,\mu_g)$.
	\end{proof}
	
	\begin{proof}[Proof of $W^{1,p}_{\mathrm{ap}}=W^{1,p}_{\mathrm{co}}$
		in Theorem~\ref{thm:sobolev-equivalence}]
		Fix $\alpha\in\Lambda$. By the Rademacher property and
		\cite[Lemma~6.6]{Radmacher}, the local diffusion
		$A=g_\alpha^{-1}$ satisfies the Rademacher property
		\eqref{rad}.
		Thus, whenever
		$f_\alpha\in W^{1,1}_{\mathrm{loc}}(\mathbb R^n)$,
		Lemmas~\ref{lem:chart-approximate-slope-localization}
		and~\ref{lem:diffusion-approximate-slope} give
		\begin{equation}\label{eq:sobolev-equivalence-coordinate-slope}
			\operatorname{ap.Lip}_{d_g}f\bigl(\phi_\alpha^{-1}(x)\bigr)
			=\operatorname{ap.Lip}_{d_{g_\alpha}}f_\alpha(x)
			=\bigl|g_\alpha(x)^{-1/2}Df_\alpha(x)\bigr|
		\end{equation}
		for almost all $x\in\mathbb R^n$.
		
		Let $f\in W^{1,p}_{\mathrm{co}}(M,g,\mu_g)$. Then each
		$f_\alpha$ belongs to $W^{1,1}_{\mathrm{loc}}(\mathbb R^n)$.
		By \eqref{eq:sobolev-equivalence-coordinate-slope} and the
		countability of the atlas,
		\[
		\operatorname{ap.Lip}_{d_g}f=|\nabla_g f|_g
		\qquad\mu_g\text{-almost everywhere on }M.
		\]
		Since $|\nabla_g f|_g\in L^p(M,\mu_g)$, we obtain
		$f\in W^{1,p}_{\mathrm{ap}}(M,d_g,\mu_g)$.
		
		Conversely, let
		$f\in W^{1,p}_{\mathrm{ap}}(M,d_g,\mu_g)$.
		By definition, each $f_\alpha$ belongs to
		$W^{1,1}_{\mathrm{loc}}(\mathbb R^n)$, so
		\eqref{eq:sobolev-equivalence-coordinate-slope} applies.
		Fix any $\alpha\in\Lambda$ and let $B_R=B(0,R)$ for $R>0$.
		Since $f,\operatorname{ap.Lip}_{d_g}f\in L^p(M,\mu_g)$,
		it follows from \eqref{ellip}, \eqref{riem-vol}, and
		\eqref{eq:sobolev-equivalence-coordinate-slope} that
		\[
		\begin{aligned}
			\int_{B_R} |f_\alpha|^p\,dx
			&\le C \int_{\phi_\alpha^{-1}(B_R)} |f|^p\,d\mu_g < \infty, \\[3pt]
			\int_{B_R} |Df_\alpha|^p\,dx
			&\le \lambda_{\alpha,R}^{-p/2}
			\int_{B_R} \bigl|g_\alpha^{-1/2}Df_\alpha\bigr|^p\,dx
			\le C \int_{\phi_\alpha^{-1}(B_R)}
			\bigl(\operatorname{ap.Lip}_{d_g}f\bigr)^p\,d\mu_g < \infty,
		\end{aligned}
		\]
		where $C=C(\alpha,R,p)$. Since these estimates hold for every $R>0$,
		we conclude that $f_\alpha\in W^{1,p}_{\mathrm{loc}}(\mathbb R^n)$
		for every $\alpha\in\Lambda$. Moreover,
		$|\nabla_g f|_g=\operatorname{ap.Lip}_{d_g}f\in L^p(M,\mu_g)$.
		Thus $f\in W^{1,p}_{\mathrm{co}}(M,g,\mu_g)$.
	\end{proof}
	
	\begin{proof}[Proof of the pointwise and energy identities in
		Theorem~\ref{thm:sobolev-equivalence}]
		Let $f$ belong to the common Sobolev space. In the proof of
		Lemma~\ref{lem:weak-upper-gradient-coordinate-characterization}, we showed that
		$|\nabla_g f|_g$ is a $p$-weak upper gradient of $f$ and that
		$|\nabla_g f|_g\le G$ $\mu_g$-almost everywhere for every
		$p$-weak upper gradient $G\in L^p(M,\mu_g)$ of $f$.
		Hence $|Df|_{\mathrm{w},p}=|\nabla_g f|_g$ $\mu_g$-almost
		everywhere. Together with \eqref{eq:sobolev-equivalence-coordinate-slope},
		this gives
		\[
		|Df|_{\mathrm{w},p}
		=\operatorname{ap.Lip}_{d_g}f
		=|\nabla_g f|_g
		\qquad\mu_g\text{-almost everywhere on }M.
		\]
		Substituting this identity into
		\eqref{eq:sobolev-equivalence-cheeger-energy}, we obtain
		\[
		\operatorname{Ch}_p(f)
		=\frac1p\int_M |\nabla_g f|_g^p\,d\mu_g.
		\qedhere
		\]
	\end{proof}
\section*{Declaration of AI use}

This series of papers grew out of Xiangyu Tang's undergraduate
thesis, completed in 2025. In that work, it was proved without AI
assistance that the uniform tangent property of the intrinsic
distance implies the intrinsic Bourgain--Brezis--Mironescu (BBM)
formula. We later recognized that the uniform tangent property
is equivalent to the Rademacher property. This observation led
us to ask whether the two conditions in De Giorgi's definition
of a quasi-Riemannian manifold are equivalent.
This equivalence was established
in~\cite[Theorem~1.1]{Radmacher}.
In~\cite{BBM}, AI tools were used to help complete the proof
that the intrinsic BBM formula implies the Rademacher property.

The authors developed the main ideas behind both theorems in
this paper. We used OpenAI's ChatGPT and Codex to help check
and refine parts of the proofs, particularly the localization
of the metric speed identity (Lemma~\ref{lem:test-plan-speed-localization}),
the computation of the approximate pointwise Lipschitz constant
(Lemma~\ref{lem:diffusion-approximate-slope}), and the characterization
of $p$-weak upper gradients in local coordinates
(Lemma~\ref{lem:weak-upper-gradient-coordinate-characterization}).
We also used these tools to organize the manuscript, check
references, edit the English, and format the \LaTeX{} source.
We take full responsibility for the content of this paper.


\begin{thebibliography}{99}
	\normalfont\normalsize
	\setlength{\itemsep}{0pt}
	
	\bibitem{Ambrosio1990}
	L.~Ambrosio,
	Metric space valued functions of bounded variation,
	\textit{Annali della Scuola Normale Superiore di Pisa -- Classe di Scienze}
	\textbf{17} (1990), no.~3, 439--478.
	
	\bibitem{AGS2013}
	L.~Ambrosio, N.~Gigli, and G.~Savar\'e,
	Density of Lipschitz functions and equivalence of weak gradients
	in metric measure spaces,
	\textit{Rev. Mat. Iberoam.}
	\textbf{29} (2013), no.~3, 969--996.
	
	\bibitem{Cheeger1999}
	J.~Cheeger,
	Differentiability of Lipschitz functions on metric measure spaces,
	\textit{Geom. Funct. Anal.}
	\textbf{9} (1999), no.~3, 428--517.
	
	\bibitem{DeGiorgi1990}
	E.~De Giorgi,
	\textit{Conversazioni di matematica
		(Anni accademici 1988--1990)},
	Quaderni del Dipartimento di Matematica
	dell'Universit\`a di Lecce, vol.~2, 1990.
	
	\bibitem{EvansGariepy1992}
	L.~C.~Evans and R.~F.~Gariepy,
	\textit{Measure Theory and Fine Properties of Functions},
	Studies in Advanced Mathematics,
	CRC Press, Boca Raton, FL, 1992.
	
	\bibitem{GigliNobili2022}
	N.~Gigli and F.~Nobili,
	A first-order condition for the independence on $p$ of weak gradients,
	\textit{J. Funct. Anal.}
	\textbf{283} (2022), no.~11, Article~109686.
	
	\bibitem{KangasniemiPrywes2025}
	I.~Kangasniemi and E.~Prywes,
	On the moduli of Lipschitz homology classes,
	\textit{J. Geom. Anal.}
	\textbf{35} (2025), Article~88.
	
	\bibitem{KoskelaMacManus1998}
	P.~Koskela and P.~MacManus,
	Quasiconformal mappings and Sobolev spaces,
	\textit{Studia Math.}
	\textbf{131} (1998), no.~1, 1--17.
	
	\bibitem{Ryborz2026}
	V.~Ryborz,
	The infinitesimal structure of manifolds
	with non-continuous Riemannian metrics,
	\textit{J. Geom. Anal.}
	\textbf{36} (2026), Article~313.
	\href{https://doi.org/10.1007/s12220-026-02556-0}
	{doi:10.1007/s12220-026-02556-0}.
	
	\bibitem{Shanmugalingam2000}
	N.~Shanmugalingam,
	Newtonian spaces: An extension of Sobolev spaces to metric measure spaces,
	\textit{Rev. Mat. Iberoam.}
	\textbf{16} (2000), no.~2, 243--279.
	
	\bibitem{BBM}
	H.~Sun, X.~Tang, and Y.~Zhou,
	\textit{Intrinsic BBM formulas and the Rademacher property},
	in preparation.
	
	\bibitem{Radmacher}
H.~Sun, X.~Tang, and Y.~Zhou,
\textit{On De Giorgi's Definition of Quasi-Riemannian Manifolds},
\href{https://arxiv.org/abs/2612.40798}
{arXiv:2612.40798} (2026).
	
\end{thebibliography}
\end{document}